\documentclass[a4paper]{amsart}

\usepackage{amsmath}
\usepackage{amsthm}
\usepackage{amsfonts}
\usepackage{amssymb}
\usepackage{amscd}
\usepackage{bbold}

\usepackage[
    left=2.5cm,
    right=2.5cm,
    top=2.5cm,
    bottom=2cm
]{geometry}

\usepackage{tikz}
\usetikzlibrary{arrows.meta}
\definecolor{support}{HTML}{D4EEE9}
\definecolor{occupied}{HTML}{187F71}
\definecolor{gridcolor}{HTML}{526A82}
\newcommand{\ind}{\mathbf{1}}
\newcommand{\kk}{\mathbb{k}}

\usepackage{graphicx}
\usepackage{booktabs}
\usepackage{multirow}
\usepackage{makecell}
\usepackage{array}
\usepackage{float}
\usepackage{subcaption}
\usepackage{caption}

\usepackage{tikz}
\usepackage{tikz-cd}
\usepackage{pgfplots}
\usepgfplotslibrary{groupplots}
\pgfplotsset{compat=1.18}

\usetikzlibrary{
    calc,
    positioning,
    3d,
    matrix
}

\usepackage{color}
\usepackage[normalem]{ulem}
\usepackage{todonotes}

\usepackage{xurl}
\usepackage[numbers]{natbib}
\usepackage{hyperref}

\newtheorem{theorem}{Theorem}[section]
\newtheorem{lemma}[theorem]{Lemma}
\newtheorem{proposition}[theorem]{Proposition}
\newtheorem{corollary}[theorem]{Corollary}

\theoremstyle{definition}
\newtheorem{definition}[theorem]{Definition}
\newtheorem{example}[theorem]{Example}

\theoremstyle{remark}
\newtheorem{remark}[theorem]{Remark}

\newenvironment{defn}
    {\begin{definition}}
    {\end{definition}}

\numberwithin{equation}{section}

\newcommand{\R}{\ensuremath{\mathbb{R}}}
\newcommand{\N}{\ensuremath{\mathbb{N}}}

\newcommand{\Z}{\ensuremath{\mathbb{Z}}}

\providecommand{\anchor}{\mathbf{o}}
\usepackage{mathtools}

\newcommand{\x}{\ensuremath{\mathbf{x}}}
\newcommand{\y}{\ensuremath{\mathbf{y}}}
\newcommand{\z}{\ensuremath{\mathbf{z}}}

\newcommand{\rank}{\ensuremath{\mathrm{rank}}}

\providecommand{\Wsign}{\widehat{W}_{1}}

\newcommand{\E}{\mathbb{E}}

\title{Stability of  Discretized   Multiparameter Persistence under Random Grid Translations}

\author[Z. Feng]{Ziqin Feng$^\ast$}
\thanks{$^\ast$Corresponding Author: \texttt{zzf0006@auburn.edu}}
\address[Ziqin Feng]{Department of Mathematics and Statistics\\Auburn University\\Auburn\\AL~36849\\USA}

 \author[A. Wachira]{Alice Wachira}
\address[Alice Wachira]{Department of Mathematics, University of Georgia,
Athens, GA 30602, USA.}

\author[G. Wei]{Guo-Wei Wei}
\address[Guo-Wei Wei]{
Department of Mathematics,
Department of Biochemistry and Molecular Biology,
and School of Computing,
University of Georgia, Athens, GA 30602, USA.}

	\date{}
\begin{document}
\begin{abstract} Sampling a multiparameter persistence module on a fixed grid can change its multigraded Betti numbers discontinuously. We show that averaging over translations of the grid restores stability. On a finite product grid, the average of any bounded, isomorphism-invariant feature is Lipschitz with respect to the $1$-presentation distance $d_\mathcal I^1$ whenever the translation law has bounded marginal densities. For persistent homology, we also give a bound in terms of the filtration grades. On a full lattice of spacing $s$ with uniform translation, the averaged
Betti measures are Lipschitz in total variation with respect to $d_\mathcal I^1$.
The constant is $2/s$ in resolution degree zero in any number of
parameters and at most $4/s$ in every degree for two parameters.
We express each averaged measure as a multilinear interpolation of
the original measure minus two terms that account for cancellations
in the sampled resolution. These terms cancel in the alternating sum.
Below an intrinsic threshold, the sampled resolution remains minimal
and the averaged measures converge to the original measures in
$1$-Wasserstein distance at rate $O(s)$. We apply the sampled-grid Betti features to the MUTAG dataset of molecular graphs.    

\end{abstract}
\maketitle


{\setcounter{tocdepth}{1} \tableofcontents}
\setcounter{page}{1}
\newpage	

\clearpage
\section{Introduction} \label{sec:introduction}

Topological data analysis (TDA) studies the shape of data. It treats a dataset, such as a point cloud, a network, or a molecular graph, as a sample from an underlying space and seeks features such as connected components, loops, and voids that are insensitive to the choice of coordinates and to small amounts of noise. TDA has become an effective approach in data science and machine learning~\cite{su2025topological}.

 The main tool of TDA is persistent homology~\cite{zomorodian2004computing}. A finite dataset has little interesting topology at any single scale, so one builds a filtration, a nested family of simplicial complexes indexed by a scale parameter. For a point cloud this is typically a Vietoris--Rips or \v{C}ech complex, obtained by growing a ball of radius $r$ around each point. Taking homology over a field $\kk$ gives a persistence module, whose barcode records the scales at which homology classes are born and die. Under suitable hypotheses, a small perturbation of the filtration changes the barcode by a small amount in bottleneck or Wasserstein distance~\cite{CEH07,CCGGO09,ST20}. These stability estimates also guide the design of numerical representations for statistical learning~\cite{Bub15,AEK17}.

Many datasets, however, come with more than one natural parameter, such as geometric scale and local density or, for the molecular graphs in Section~5, the distances to the nearest and to the farthest landmark atom. Filtering by all parameters simultaneously and taking homology gives an $\R^n$-persistence module $M$~\cite{CZ09,BL23}, which can retain directional information that a single-parameter filtration discards (Example~2.1). For $n\geq 2$, such modules need not decompose into interval modules and admit no complete discrete invariant~\cite{CZ09}. This motivates the study of computable invariants that capture different aspects of their structure, including the Hilbert function $a\mapsto\dim_\kk M(a)$ for $a\in\R^n$~\cite{BL23,OS24}, the rank invariant~\cite{CZ09}, and multigraded Betti numbers~\cite{LW22,OS24}. The latter record the grades and multiplicities of generators, relations, and higher relations in a minimal free resolution. For finitely presented modules, multigraded Betti numbers determine the Hilbert function, and they are among the principal outputs of multiparameter persistence software~\cite{LW15,LW22,KR21,OS24}. They are the invariants studied in this paper.

 The interleaving distance $d_\mathcal I$  is the largest distance satisfying the corresponding stability property over prime fields \cite{Les15}. However, computing it is already NP-hard in two parameters over a fixed finite field \cite{BBK20}. The matching distance compares the barcodes obtained by restricting the modules to lines with positive direction vectors and provides a lower bound for the interleaving distance \cite{CDFFL13,Lan18}. 
 For finitely presented modules, $d_\mathcal I$ admits a description in terms of compatible presentations: it equals the infimum, over all such pairs of presentations, of the largest $\ell^\infty$ displacement between corresponding generator and relation grades~\cite[Theorem~3.7]{BjL21}. Replacing this maximum by an $\ell^p$ cost, Bjerkevik--Lesnick introduced the $p$-presentation distances $d_\mathcal I^p$, with $d_\mathcal I^\infty=d_\mathcal I$. A distance is \emph{$p$-stable} if, for filtrations of the same finite complex, the distance between the corresponding homology modules is bounded by the $\ell^p$ norm of the change in filtration grades~\cite[Definition~1.3]{BjL21}. For $n\in\{1,2\}$, the distance $d_\mathcal I^p$ is $p$-stable and, over prime fields, it is the largest $p$-stable distance~\cite[Theorem~1.9(ii)]{BjL21}.

 We work with $d_\mathcal I^1$ for two reasons. First, it controls the signed $1$-Wasserstein distance between Betti signed barcodes for $n\in\{1,2\}$~\cite[Theorem~1.5]{OS24}. Second, it fits the sampling mechanism studied here. When a grid is translated uniformly at random, the probability that a grid level separates two corresponding grades is bounded by a multiple of their $\ell^1$ displacement (Figure~1). The expected effect of a perturbation on a sampled module is therefore governed by $\ell^1$ costs rather than $\ell^\infty$ costs.
 
Betti numbers in a single resolution degree are not stable with respect to these distances. Modules that are arbitrarily close in interleaving distance may have different numbers of minimal generators, so their Betti grades need not admit a bijective matching within each resolution degree~\cite[Figure~1]{OS24}. Oudot--Scoccola address this difficulty by allowing Betti grades of opposite resolution parity within the same module to be matched. They prove stability of the resulting Betti signed barcodes in a signed bottleneck dissimilarity with respect to $d_\mathcal I$ in every number of parameters, and in the signed $1$-Wasserstein distance with respect to $d_\mathcal I^1$ for $n\in\{1,2\}$~\cite[Theorems~1.1 and~1.5, and Remark~3.3]{OS24}. These results control the alternating sum of the Betti data. Feature vectors used in practice, including those in Section~5, instead record Betti numbers in each resolution degree separately and evaluate them on a finite grid. Our goal is stability for such grid-sampled features in individual resolution degrees.

\textbf{Sampling on grids.}
Applying these stability results to numerical representations
requires understanding the effect of grid sampling. For example,
Hilbert functions and their M\"obius inversions can be computed
on finite grids \cite[Sections~7.1.2 and~9]{OS24}, and grid
evaluations also arise in numerical representations of
multiparameter persistence
\cite{Vip20,CB20,CFKLW19,LSCBO23}. When features are computed
from a module restricted to a grid, their stability depends
on how this restriction changes the module.

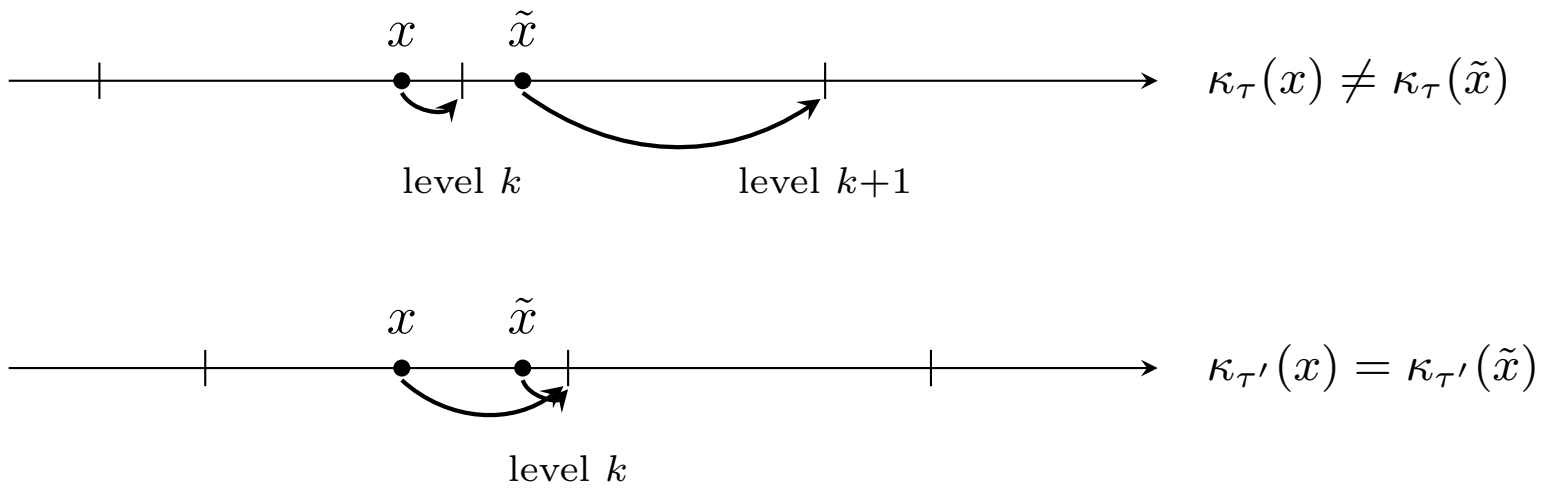
\begin{figure}[ht]
\centering
\begin{tikzpicture}[x=1cm,y=1cm,>=stealth]
  \draw[->] (0,0) -- (7.6,0);
  \foreach \t in {0.6,3.0,5.4} {\draw (\t,0.12) -- (\t,-0.12);}
  \fill (2.6,0) circle (1.6pt) node[above=3pt] {$x$};
  \fill (3.4,0) circle (1.6pt) node[above=3pt] {$\tilde x$};
  \draw[->,thick] (2.6,-0.08) to[bend right=55] (2.97,-0.12);
  \draw[->,thick] (3.4,-0.08) to[bend right=35] (5.37,-0.12);
  \node[below] at (3.0,-0.45) {\scriptsize level $k$};
  \node[below] at (5.4,-0.45) {\scriptsize level $k{+}1$};
  \node[right] at (7.8,0) {\small $\kappa_\tau(x)\neq\kappa_\tau(\tilde x)$};
  \begin{scope}[yshift=-1.9cm]
    \draw[->] (0,0) -- (7.6,0);
    \foreach \t in {1.3,3.7,6.1} {\draw (\t,0.12) -- (\t,-0.12);}
    \fill (2.6,0) circle (1.6pt) node[above=3pt] {$x$};
    \fill (3.4,0) circle (1.6pt) node[above=3pt] {$\tilde x$};
    \draw[->,thick] (2.6,-0.08) to[bend right=40] (3.67,-0.12);
    \draw[->,thick] (3.4,-0.08) to[bend right=60] (3.70,-0.14);
    \node[below] at (3.7,-0.45) {\scriptsize level $k$};
    \node[right] at (7.8,0) {\small $\kappa_{\tau'}(x)=\kappa_{\tau'}(\tilde x)$};
  \end{scope}
\end{tikzpicture}
\caption{Rounding in one coordinate on a translated lattice of spacing $s$. A grade rounds to the first level at or above it. Two grades $x$ and
$x+\varepsilon$, with $\varepsilon\geq0$, round to different indices
exactly when a lattice level lies in $[x,x+\varepsilon)$.
For a uniform translation on $[0,s)$, the probability of this event
is $\min\{1,\varepsilon/s\}$.}
\label{fig:rounding}
\end{figure}

Fix a product grid $G$ and a translation $\tau$. Each 
grade $x$ in the presentation of a module visible on $G+\tau$ is assigned its first visible grid
index $\kappa_\tau^G(x)$. This assignment is discontinuous at
grid levels (Figure~\ref{fig:rounding}). For example, suppose
that both $x$ and $x+\varepsilon e_1$ are visible and that a
grid level separates their first coordinates. The sampled
degree-zero Betti tables of $\kk_{\uparrow x}$ and
$\kk_{\uparrow x+\varepsilon e_1}$ then differ by two in
$\ell^1$ norm, even though the $d_\mathcal I^1$ distance between the
original modules is at most $\varepsilon$.

\textbf{Our approach.}
We sample both modules using the same random translation.
A presentation grade changes its rounded index only if a translated
grid level separates two corresponding coordinates. We bound the
probability of such a separation and then estimate its effect on the
feature. This gives a Lipschitz bound for the averaged feature in
terms of $d_\mathcal I^1$. 

This approach retains a direct interpretation through features of sampled modules. It develops the use of $d_{\mathcal I}^1$ for stable numerical representations proposed by Bjerkevik--Lesnick \cite[Section~1.6]{BjL21} and complements signed-barcode stability \cite{OS24} by controlling averaged sampled Betti data in individual resolution degrees.

\textbf{Main results.} Throughout, $M$ and $N$ are finitely presented
$\R^n$-persistence modules over a fixed field $\kk$.
We write $d_{\mathcal I}^1$ for the $1$-presentation distance
introduced by Bjerkevik--Lesnick \cite{BjL21}, recalled in
Section~\ref{sec:main}. Sampling preserves exact sequences. Thus, a
presentation of $M$ induces a presentation of the sampled-grid module $M_{G,\tau}$
by rounding each visible grade to its first visible grid
index and omitting summands that are not visible
(Lemma~\ref{lem:sampling-exact}). We summarize the main results below, with
precise statements and proofs in the indicated sections.

\emph{Averaged grid features are Lipschitz in $d_\mathcal I^1$ (Section~\ref{sec:main}).} Let $\Psi$ be a
feature rule with values in $[0,C]^{m}$ (Definition~\ref{defn:feature-rule}), such as
capped values of the Hilbert function, of the rank of a structure map,  or of a
Betti number at fixed indices. Let the probability distribution $\nu$ have $r$-th
marginal density at most $\rho_r$, let $G$ have $m_r$ levels in coordinate
$r$, and define $\overline\Psi_{G,\nu}(M)=\int\Psi(M_{G,\tau})\,d\nu(\tau)$. Our
first main result holds in any number of parameters:
\[
  \bigl\|\overline\Psi_{G,\nu}(M)-\overline\Psi_{G,\nu}(N)\bigr\|_2
  \le C\sqrt{m}\,\Bigl(\max_{1\le r\le n}\rho_rm_r\Bigr)\,d_\mathcal I^1(M,N)
\]
(Theorem~\ref{thm:presentation-coupling} and Corollary~\ref{cor:presentation-distance}). For persistent homology of a 
filtration of a simplicial complex, Corollary~\ref{cor:filtration-coupling} bounds the same difference directly by the change of
the filtration values on the $q$- and $(q+1)$-simplices in the complex.

\emph{Averaged Betti measures are stable (Sections~\ref{sec:unclipped-generators}
and~\ref{sec:stabiligy_bifiltration}).} On the infinite lattice $\mathbf o+s\Z^n$ with $\tau$ uniform on $[0,s)^n$ with $\anchor$ being a point in $\R^n$ and $s>0$,
the averaged Betti measure $\overline\mu^{s,\anchor}_i(M)$ assigns to the point
$\anchor+sz$ the expected $i$-th Betti number at index $z$ of the sampled-grid
module. For every $n$,
\[
  \bigl\|\overline\mu^{s,\anchor}_0(M)-\overline\mu^{s,\anchor}_0(N)\bigr\|_{tv}
  \le\frac2s\,d_\mathcal I^1(M,N)
\]
(Theorem~\ref{thm:unclipped-beta0}), and for $n=2$ the same holds in resolution degrees $1$ and $2$ with $4/s$
in place of $2/s$ (Theorem~\ref{cor:bigraded-separate-stability}), which covers every degree. Small perturbations can change Betti counts in individual
resolution degrees \cite[Figure~1]{OS24}. Sampling allows a generator--relation pair to cancel when their grades round to the same grid index and the corresponding differential entry is nonzero. Averaging over translations accounts for how frequently these cancellations occur.

\emph{Recovery of Betti measures
(Section~\ref{sec:rounded-resolutions}).}
Let $M$ admit a finite minimal free resolution with finite-rank
terms, and let $\mu_i(M)$ denote its $i$-th Betti measure.
As the lattice spacing decreases, the averaged sampled Betti
measures converge weakly to the original Betti measures:
\[
\overline\mu_i^s(M)\rightarrow u_i(M)
\qquad\text{as }s\downarrow0,
\]
for every resolution degree $i$ (Theorem~\ref{thm:betti-recovery}).

\emph{Signed stability (Section~\ref{sec:stabiligy_bifiltration}).} The alternating sum
$S^{\anchor}_s(M)=\sum_i(-1)^i\,\overline\mu^{s,\anchor}_i(M)$ is therefore the
interpolation of the signed measure of the Betti signed barcode
of~\cite{OS24}. It is $\frac2s$-Lipschitz with respect to the signed Betti
matching distance $\Wsign$ (Theorem~\ref{thm:signed-hat-stability}), hence $\frac{2n}{s}$-Lipschitz with
respect to $d_\mathcal I^1$ for $n\in\{1,2\}$ (Corollary~\ref{cor:signed-hat-presentation-stability}).

Taken together, these results make the spacing $s$ a resolution parameter.
For $s\le\eta(M)$ the averaged Betti measures are within $O(s)$ of the Betti
measures in $W_1$, while their Lipschitz constants with respect to $d_\mathcal I^1$ grow
like $1/s$.

\textbf{Related work}
\emph{Distances.} Besides the interleaving, matching and presentation
distances~\cite{Les15,CDFFL13,Lan18,BjL21}, several other $\ell^p$-type
distances on multiparameter modules have been proposed (see the discussion
in~\cite[Section~1.5]{BjL21}). We use the $1$-presentation distance $d_{\mathcal I}^{1}$
for two reasons. First, the stability of Betti signed
barcodes with respect to this distance was established
in~\cite{OS24}. Second, for $n\leq 2$ and coefficients
in a prime field, $d_{\mathcal I}^{1}$ is the largest
among all $1$-stable distances on finitely presentable
$n$-parameter persistence modules
\cite[Theorem~1.9(ii)]{BjL21}.

\emph{Signed invariants.} Signed barcodes~\cite{BOO21,OS24}, M\"obius
inversion~\cite{KM21} and virtual persistence diagrams~\cite{BE22} represent
invariants of multiparameter modules by signed measures. The signed
$1$-Wasserstein distance is the Kantorovich norm of the difference of the
associated signed measures~\cite[Proposition~6.11]{OS24}. Our averaged
measures are supported on a lattice and compared in total variation, which
is natural once the spacing is fixed.

\emph{Vectorizations.} Hilbert functions and Euler characteristics have been
evaluated on grids and compared in $L^p$~\cite{BCN18,BAG21}; these
vectorizations ignore the internal maps~\cite[Section~1.5]{BjL21}.
Multiparameter persistence landscapes are stable with respect to $d_\mathcal I$ and
the $L^\infty$ distance~\cite{Vip20}; multiparameter persistence images are
stable only under special conditions~\cite{CB20}.  And Corbet et al.~\cite{CFKLW19} introduced a kernel for
two-parameter persistent homology and established a stability
bound for the associated feature map that depends linearly
on the size of the input bifiltrations. Signed-measure vectorizations of Hilbert and Euler characteristic
functions are developed in~\cite{LSCBO23}. These works share a
discretization step, the passage from $\R^n$ to a grid, and our results
address that step directly. In one parameter, Wasserstein
stability~\cite{ST20} underlies the stability of
vectorizations~\cite{Bub15,AEK17}.

\textbf{Organization}
Section~\ref{sec:prel} recalls persistence modules, multigraded modules, minimal free
resolutions and grid sampling, and gives a motivating example (Example~\ref{ex:squares}).
Section~\ref{sec:main} treats averaged features on finite grids. Section~\ref{sec:full_lattice} treats the
averaged Betti measures on the full lattice: degree-$0$ stability in
Section~\ref{sec:unclipped-generators}, the exact description in Section~\ref{sec:rounded-resolutions}, and two-parameter and
signed stability in Section~\ref{sec:stabiligy_bifiltration}. Section~\ref{sec:applications} illustrates the applications of sampled-grid features on MUTAG dataset of molecular graphs. Appendix~\ref{supp:mutag-features} gives the construction,
a worked example, and the evaluation protocols.

\section{Notations and Preliminaries}\label{sec:prel}

Let $\kk$ be a field and $(P, \leq)$ be a partially ordered set (poset). We equip $\R^n$ and $\Z^n$ with the coordinatewise partial order.

\textbf{$P$-persistence module.} A $P$-persistence module $M$ is a functor that assigns a vector space $M(p)$ to each $p\in P$ and linear maps $M(p\le p'): M(p)\rightarrow M(p')$ to each pair, $p\leq p'$ in $P$ such that \[M(p\leq p)=\operatorname{id}_{M(p)} \text{ and }
M(p'\leq p'')\circ M(p\leq p')=M(p\leq p'') \text{ for }
p\leq p'\leq p''.\] The standard rank invariant of $M$ is
\[
\operatorname{rk}_M(p,p')=\rank M(p\le p'),\qquad p\le p'.
\]
The Hilbert function of $M$ assigns  $\dim_\kk M(p)$ to each $p\in P$.

A morphism $f:M\to N$ between two $P$-persistence modules
$M,N$ is a family of linear maps
$f_p:M(p)\to N(p)$, indexed by $p\in P$, such that for every
$p\leq q$,
$$
N(p\leq q)\circ f_p
=
f_q\circ M(p\leq q).
$$

Equivalently, the following diagram commutes for every $p\leq q$:
\begin{equation*}
\begin{tikzcd}[row sep=large, column sep=large]
M(p) \arrow[r, "{M(p\leq q)}"] \arrow[d, "f_p"']
  & M(q) \arrow[d, "f_q"] \\
N(p) \arrow[r, "{N(p\leq q)}"']
  & N(q)
\end{tikzcd}
\end{equation*}

\textbf{$P$-filtration.} Let $K$ be a simplicial complex. A $P$-filtration map $\alpha$ of $K$ is a mapping from $K$ to $P$ such that $\alpha(\sigma)\leq \alpha (\sigma')$ whenever $\sigma$ is a face of $\sigma'$. We define $K^{\alpha}(p) =\{\sigma: \alpha(\sigma)\leq p \}$ which is a subcomplex of $K$ since $\alpha$ is face-monotone. For each degree $q\geq 0$, any $P$-filtration map $\alpha$ of $K$ induces a $P$-persistence module $M_{K, q}^\alpha$ with $M_{K, q}^\alpha (p)=H_q(K^\alpha(p); \kk)$ for each $p\in P$.  A bifiltration is a $P$-filtration when $P=T_1\times T_2$ with coordinatewise order and $T_i$ being a total order for $i=1, 2$. 

\textbf{Multigraded $R$-Modules.} The polynomial ring $R=\kk[u_1,\ldots,u_n]$ has the standard
$\mathbb{Z}^n$-grading, with $\deg u_i=e_i$, where
$e_i$ is the $i$th standard basis vector.
 A multigraded $R$-module is an $R$-module $V$ equipped with a vector space decomposition $V=\bigoplus_{p\in\mathbb{Z}^n}V_p$ such that $u_iV_p\subseteq V_{p+e_i}$ for each $p\in\mathbb{Z}^n$ and $ 1\leq i\leq n$. A nonzero element of $V_p$ is homogeneous of multidegree $p$.
When $n=2$, we call $V$ a bigraded module.

A morphism of multigraded modules is an $R$-linear map $\psi:V\to W$ satisfying
$\psi(V_p)\subseteq W_p$ for each $p\in\mathbb{Z}^n$. Write $\mathbb{N}=\{0,1,2,\ldots\}$.  For each $b=(b_1,\ldots,b_n)\in\mathbb{N}^n$, denote
$u^b=u_1^{b_1}\cdots u_n^{b_n}$. Then, 
multiplication by $u^b$ maps $V_p$ to $V_{p+b}$.

The category of $\mathbb Z^n$-persistence modules is equivalent to
the category of multigraded $R$-modules with degree-preserving maps
\cite{BL23,CZ09}. We write $V(M)$ for
the graded module corresponding to $M$.  

\textbf{Minimal free resolutions.}  For $a\in\mathbb{Z}^n$, define the graded shift $R(-a)$ by $R(-a)_p=R_{p-a}.$ Thus $R(-a)$ has a generator in multidegree $a$.
Then it corresponds to the 
free $\Z^n$-persistence module with value $\kk$ at $p\geq a$
and zero elsewhere. A multigraded free $R$-module $F$ is a direct sum of the graded shifts $$R(-a_1)\oplus\cdots \oplus R(-a_m),$$ 
where $a_1, \ldots, a_m\in \Z^n$ and $m$ is the free-module rank of $F$.  A multigraded $R$-module $V$ is finitely generated precisely when there is an exact sequence $F_0
\xrightarrow{\pi}V
\longrightarrow0$ with $F_0$ being a multigraded free $R$-module with finite generators. 

A \textit{free resolution} of a multigraded $R$-module $V$ is an exact
sequence
$$\cdots\xrightarrow{d_3}F_2
\xrightarrow{d_2}F_1
\xrightarrow{d_1}F_0
\xrightarrow{\pi}V
\longrightarrow0,$$
where each $R$-module $F_i$ is multigraded free.
The resolution is \textit{minimal} if $d_i(F_i)\subseteq (u_1,\ldots,u_n)F_{i-1}$ for $i\geq 1.$

\textbf{Multigraded Betti numbers.} Let $V$ be a finitely generated multigraded $R$-module.
Writing the terms of a minimal graded free resolution
as sums of graded shifts gives
\begin{equation}\label{eq:betti-free-decomposition}
\cdots \longrightarrow
\bigoplus_{a\in\mathbb{Z}^n}R(-a)^{\beta_{1,a}(V)}
\longrightarrow
\bigoplus_{a\in\mathbb{Z}^n}R(-a)^{\beta_{0,a}(V)}
\longrightarrow V\longrightarrow0.
\end{equation}
The multiplicity $\beta_{i,a}(V)$ is the
\textit{$i$th multigraded Betti number of $V$ at grade $a$}.
These multiplicities are independent of the chosen
minimal resolution. In other words, with $\kk=R/(u_1,\ldots,u_n)$,
\begin{equation}\label{eq:betti-tor}
\beta_{i,a}(V)
=
\dim_{\kk}\operatorname{Tor}_i^R(V,\kk)_a,
\end{equation}
where $\operatorname{Tor}_i^R(V,\kk)$ is the $i$th
homology of $F_\bullet\otimes_R\kk$ for a graded free
resolution $F_\bullet\to V$, and the subscript $a$
denotes its homogeneous component of multidegree $a$.

\textbf{Finite grid representations.} Let $M$ be a $\R^n$-persistence module. For each $1\leq r\leq n$ pick ordered coordinate levels
\[
T_r=\{t_{r,0}<\cdots<t_{r,m_r-1}\} \text{ with } m_r\ge1.
\]
Let $G$ be the grid $\prod_{r=1}^nT_r$. Fix  a translation vector $\tau\in\R^n$. We  define the grid module $M_{G, \tau}$ of $M$ on the translated grid in the following
\begin{equation}\label{eq:sampling}
M_{G,\tau}(p)=
\begin{cases}
M(t_{1,\min(p_1,m_1-1)}+\tau_1,\ldots,
t_{n,\min(p_n,m_n-1)}+\tau_n),&p\in\N^n,\\
0,&p\notin\N^n.
\end{cases}
\end{equation}
The linear maps of the module $M_{G,\tau}$ are those of $M$ at the corresponding translated grid points. We extend this module to $\Z^n$ by setting $M_{G, \tau}(p)=0$ if any coordinate of $p$ is negative. The $\Z^n$-indexed grid-sampled module $M_{G, \tau}$ gives a discrete approximation of $M$. However, this approximation can  miss the feature of $M$ entirely. For example, a module supported on \([0.3,0.7)\times[0,\infty)\) is nonzero but its sampled-grid module on \(\{0,1,2\}\times\{0,1\}\) without translation is the zero module. Hence the entries in the sampled Betti table are all $0$. 

\textbf{Why multiparameter persistence?} The following example shows how a bifiltration can retain directional
information that the Euclidean Vietoris--Rips filtration discards.
We compare two congruent squares and compute their sampled Betti tables.

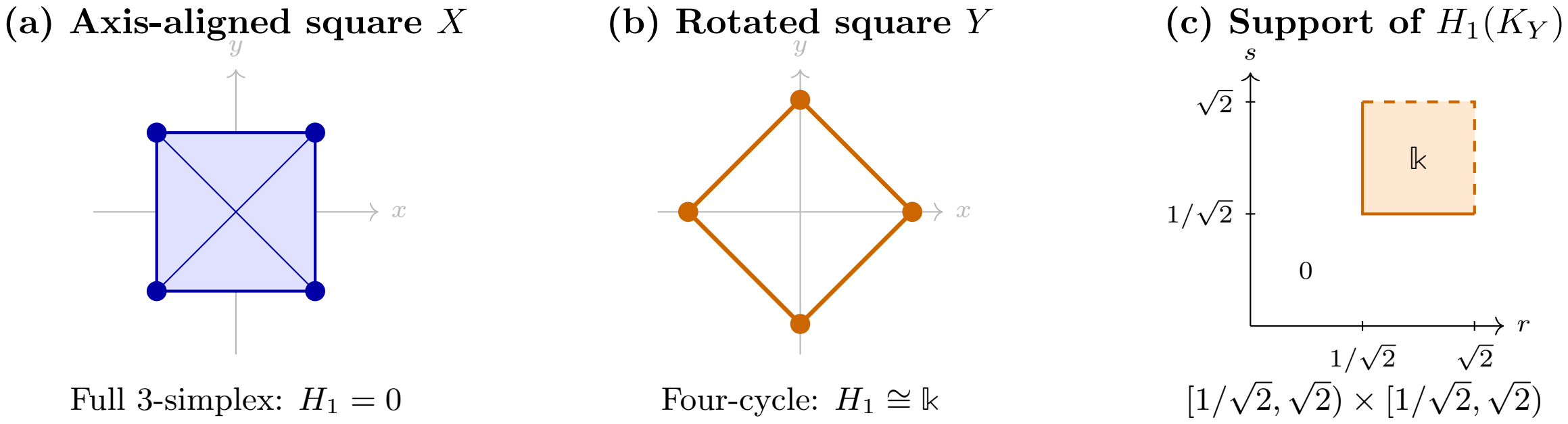
\begin{figure}[htbp]
\centering
\begin{minipage}[t]{0.31\textwidth}
\centering
\textbf{(a) Axis-aligned square $X$}\par\smallskip
\begin{tikzpicture}[scale=1.55]
\path[use as bounding box] (-1,-1) rectangle (1,1);
\draw[gray!55,->] (-.9,0)--(.9,0) node[right,font=\scriptsize] {$x$};
\draw[gray!55,->] (0,-.9)--(0,.9) node[above,font=\scriptsize] {$y$};
\fill[blue!12] (-.5,-.5) rectangle (.5,.5);
\draw[blue!65!black,thick] (-.5,-.5)--(.5,-.5)--(.5,.5)--(-.5,.5)--cycle;
\draw[blue!65!black] (-.5,-.5)--(.5,.5) (-.5,.5)--(.5,-.5);
\foreach \x in {-.5,.5} \foreach \y in {-.5,.5}
  \fill[blue!65!black] (\x,\y) circle (1.8pt);
\end{tikzpicture}\par
\small Full $3$-simplex: $H_1=0$
\end{minipage}\hfill
\begin{minipage}[t]{0.31\textwidth}
\centering
\textbf{(b) Rotated square $Y$}\par\smallskip
\begin{tikzpicture}[scale=1.55]
\path[use as bounding box] (-1,-1) rectangle (1,1);
\draw[gray!55,->] (-.9,0)--(.9,0) node[right,font=\scriptsize] {$x$};
\draw[gray!55,->] (0,-.9)--(0,.9) node[above,font=\scriptsize] {$y$};
\draw[orange!80!black,very thick] (.7071,0)--(0,.7071)--(-.7071,0)--(0,-.7071)--cycle;
\foreach \p in {(.7071,0),(0,.7071),(-.7071,0),(0,-.7071)}
  \fill[orange!80!black] \p circle (1.8pt);
\end{tikzpicture}\par
\small Four-cycle: $H_1\cong\kk$
\end{minipage}\hfill
\begin{minipage}[t]{0.31\textwidth}
\centering
\textbf{(c) Support of $H_1(K_Y)$}\par\smallskip
\begin{tikzpicture}[scale=1.55]
\path[use as bounding box] (-.28,-.28) rectangle (1.72,1.72);
\fill[orange!18] (.7071,.7071) rectangle (1.4142,1.4142);
\draw[->] (0,0)--(1.6,0) node[right,font=\scriptsize] {$r$};
\draw[->] (0,0)--(0,1.6) node[above,font=\scriptsize] {$s$};
\draw[orange!80!black,thick] (.7071,1.4142)--(.7071,.7071)--(1.4142,.7071);
\draw[orange!80!black,thick,dashed] (.7071,1.4142)--(1.4142,1.4142)--(1.4142,.7071);
\foreach \t/\lab in {.7071/{1/\sqrt 2},1.4142/{\sqrt 2}} {
  \draw (\t,.03)--(\t,-.03) node[below,font=\scriptsize] {$\lab$};
  \draw (.03,\t)--(-.03,\t) node[left,font=\scriptsize] {$\lab$};
}
\node[font=\small] at (1.06,1.06) {$\kk$};
\node[font=\scriptsize] at (.35,.35) {$0$};
\end{tikzpicture}\par
\small $[1/\sqrt 2,\sqrt 2)\times[1/\sqrt 2,\sqrt 2)$
\end{minipage}
\caption{Congruent Euclidean squares distinguished by coordinatewise
thresholds. Panels (a) and (b) show the clique complexes at parameters $(r,s)=(1,1)$.  Panel (c) shows
the support of the rotated square's $H_1$ persistence module.}
\label{fig:squares}
\end{figure}

\begin{example}\label{ex:squares}
Consider the two point  sets
\[
X=\{(\pm\tfrac12,\pm\tfrac12)\},\qquad
Y=\{(\pm 1/\sqrt2,0),(0,\pm 1/\sqrt2)\}.
\]
These are vertices of Euclidean unit squares related by a $45^\circ$ rotation. Hence their one-parameter Vietoris--Rips 
filtrations using $\ell_2$-metric are isomorphic. Both have persistence barcodes
\[
H_0:\ [0,\infty)\ \sqcup\ 3[0,1),\qquad
H_1:\ [1,\sqrt2),
\]
without higher homology. Here, $[0,\infty)\ \sqcup\ 3[0,1)$ represents a multiset containing one copy of $[0, \infty)$ and three copies of $[0, 1)$. 

Then we consider the coordinatewise bifiltration over $X$ and $Y$. For $Z=X$ or $Y$, we define the following bifiltration
\[
K_Z(r,s)=\{\varnothing\ne\sigma\subseteq Z:
\max_{x,y\in\sigma}|x_1-y_1|\le r,\quad
\max_{x,y\in\sigma}|x_2-y_2|\le s\bigr\},
\text{ with }r,s\ge0,
\]
and set $K_Z(r,s)=\varnothing$ whenever $r<0$ or $s<0$.
All vertices enter at $(0,0)$. The parameters $r$ and $s$ bound
horizontal and vertical separation, respectively.

For the dataset $X$, the simplicial complex consists of four vertices when $r,s<1$, two disjoint
edges when exactly one parameter is at least $1$, and the full $3$-simplex
when both are at least $1$. Hence $\R^2$-persistence module $H_1(K_X)$ is the zero module. 

For the dataset $Y$, the four
side edges all have grade $(1/\sqrt2,1/\sqrt2)$; on the other hand,  the opposite-vertex edges have grades
$(\sqrt 2,0)$ and $(0,\sqrt 2)$. The four-cycle therefore exists precisely when
$1/\sqrt2\le r<\sqrt 2$ and $1/\sqrt2\le s<\sqrt 2$. Over the
field $\kk$, the corresponding $\R^2$-persistence modules are
\[
H_1(K_X)=0,\qquad
H_1(K_Y)\cong\kk_{[1/\sqrt 2,\sqrt 2)\times[1/\sqrt 2,\sqrt 2)},
\]
where the rectangle module over $Y$ has value $\kk$ on the indicated rectangle,
identity maps within it, and zero values elsewhere (Figure~\ref{fig:squares}).

\medskip
We now sample the two $H_1$ modules on
$G=\{0,1/\sqrt 2,\sqrt 2\}^2$ with $\tau=(0,0)$.
Over $R=k[u,v]$, the resulting graded modules are
$V_X=0$ and $V_Y\cong(R/(u,v))(-1,-1)$. The minimal free resolution of $V_Y$ is 
\[
0\longrightarrow R(-2,-2)
\xrightarrow{\ (v,-u)^{\mathsf T}\ }
R(-2,-1)\oplus R(-1,-2)
\xrightarrow{\ (u,v)\ }R(-1,-1)
\longrightarrow V_Y\longrightarrow0.
\]
Its only nonzero multigraded Betti entries are
\[
\beta_{0,(1,1)}=\beta_{1,(2,1)}=\beta_{1,(1,2)}=\beta_{2,(2,2)}=1,
\]
whereas each of the multigraded Betti entries for $V_X$ vanishes. 
The indices $i=0,1,2$ describe the generators, relations, and higher
relations. 
\end{example}

\section{Stability of features from finite sampled-grid presentations}\label{sec:main}

Sampling on a finite grid gives us a simpler module from which to compute a feature. However even a small change in the grid can change the feature sharply. Next we show that, for bounded features and a suitable distribution of grid translations, the average of the features over the translation remains stable.

\textbf{Averaging the bounded features from a sampled-grid approximation. } A fixed grid may miss a feature entirely, as the example~\ref{example:averagedgridfeatures} shows. We now ask how much a feature can change on average when
we translate the grid. Throughout this section, $G$ is a finite product
grid and $R=k[u_1,\ldots,u_n]$.

\begin{defn}\label{defn:feature-rule} Fix $C>0$ and $m\geq1$. A \emph{feature rule} assigns to each finitely
generated $\mathbb Z^n$-graded $R$-module $V$ a vector
$\Psi(V)\in[0,C]^m$ such that $\Psi(V)=\Psi(W)$ whenever $V$ and $W$
are isomorphic as graded modules. We abbreviate
$\Psi(V(M_{G,\tau}))$ to $\Psi(M_{G,\tau})$.   \end{defn}

\begin{example} Consider two grid persistence modules over $\{0, 1\}$  with
structure maps
\[
V:\quad \kk^2 \xrightarrow{\ d_V\ } \kk,
\qquad d_V(x,y)=x,
\qquad\qquad
W:\quad \kk^2 \xrightarrow{\ d_W\ } \kk,
\qquad d_W(x,y)=y.
\]
Define $\phi_0(x,y)=(y,x)$ at index $0$ and
$\phi_1=\mathrm{id}_{\kk}$ at index $1$. Both maps are isomorphisms,
and they commute with the structure maps because
\[
d_W\bigl(\phi_0(x,y)\bigr)=d_W(y,x)=x=\phi_1\bigl(d_V(x,y)\bigr).
\]
Thus $V\cong W$.

The rank of the structure map is $1$ in both modules and is invariant
under isomorphism. The first matrix entry, however, changes from $1$
to $0$ under the indicated change of basis.
\end{example}
The Hilbert function at a fixed grid index, the rank of a structure map between fixed indices, and a multigraded Betti number at a fixed resolution degree and grade are all isomorphism-invariant. Hence selecting finitely many of these quantities and capping each at a fixed value gives a bounded feature vector.

Let $\nu$ be a Borel probability measure on $\R^n$. For an $\R^n$-persistence module $M$ such that $\tau\to \Psi(M_{G, \tau})$ is Borel measurable, we define the average of the feature rule $\Psi$ with grid $G$ over all the translation $\tau$ by 
\[\overline{\Psi}_{G, \nu}(M)=\int_{\R^n}\Psi(M_{G, \tau})d\nu(\tau).\]
Note that measurability holds for every fintely presented module $M$.

\begin{example}\label{example:averagedgridfeatures}Let $M=\kk_S$ be the rectangle persistence module supported on
\[
S=[0.3,0.7)\times[0,\infty).
\]
Thus $M_p=\kk$ for $p\in S$ and $M_p=0$ otherwise, with identity
structure maps between comparable points of $S$ and zero maps otherwise.
Take the grid $G=\{0,1,2\}\times\{0,1\}$ and let the translation $
\tau=(\tau_1,\tau_2)$ be uniformly distributed on $[0,1]^2$. 

For each sampled-grid module $M_{G,\tau}$, order the grid vertices as
\[
(g_1,\ldots,g_6)=\bigl((0,0),(0,1),(1,0),(1,1),(2,0),(2,1)\bigr)
\]
and define a feature rule by
\[
\Psi(M_{G,\tau})=\bigl(\ind_{\{(M_{G,\tau})_{g_1}\ne0\}},\ldots,
                  \ind_{\{(M_{G,\tau})_{g_6}\ne0\}}\bigr)\in[0,1]^6.
\]
This feature is bounded and invariant under isomorphisms of grid modules.
Since $\tau_2\ge0$, the two sampled points in the leftmost grid column of $G+\tau$
belong to $S$ when $0.3\le\tau_1<0.7$.
The other four sampled points of the grid  $G+\tau$ have first coordinate $\geq 1$ and
therefore lie outside $S$. Consequently,
\[
\Psi(M_{G,\tau})
=\ind_{[0.3,0.7)}(\tau_1)(1,1,0,0,0,0).
\]
Because $\nu$ has density $\ind_{[0,1]^2}$ with respect to planar
Lebesgue measure,
\begin{align*}
\overline{\Psi}_{G,\nu}(M)
&=\int_0^1\int_0^1
  \ind_{[0.3,0.7)}(\tau_1)(1,1,0,0,0,0)
  \,d\tau_1\,d\tau_2\\
&=(0.7-0.3)(1,1,0,0,0,0)\\
&=\boxed{\left(\frac25,\frac25,0,0,0,0\right)}.
\end{align*}
Each of the first two entries is the probability that the corresponding
sampled vector space is nonzero.

\begin{figure}[ht]
\centering
\begin{minipage}[t]{0.49\textwidth}
\centering
\textbf{(a) A translated grid}\\[6pt]
\begin{tikzpicture}[x=1.5cm,y=1.5cm,>=Stealth,font=\small]
  \fill[support] (0.3,0) rectangle (0.7,2.05);
  \draw[occupied,dashed] (0.3,0)--(0.3,2.05);
  \draw[occupied,dashed] (0.7,0)--(0.7,2.05);
  \draw[occupied,->] (0.5,1.77)--(0.5,2.13);
  \draw[->] (-0.12,0)--(3.05,0) node[right] {$x_1$};
  \draw[->] (0,-0.08)--(0,2.2) node[above] {$x_2$};
  \foreach \x in {1,2,3}
    \draw (\x,0.04)--(\x,-0.04) node[below] {$\x$};
  \node[below left] at (0,0) {$0$};
  \draw (0.3,0.035)--(0.3,-0.035) node[below,font=\scriptsize] {$0.3$};
  \draw (0.7,0.035)--(0.7,-0.035) node[below,font=\scriptsize] {$0.7$};
  \draw (0.04,1)--(-0.04,1) node[left] {$1$};
  \draw[gridcolor] (0.5,0.35)--(2.5,0.35);
  \draw[gridcolor] (0.5,1.35)--(2.5,1.35);
  \foreach \x in {0.5,1.5,2.5}
    \draw[gridcolor] (\x,0.35)--(\x,1.35);
  \foreach \x in {1.5,2.5}
    \foreach \y in {0.35,1.35}
      \filldraw[draw=gridcolor,fill=white,line width=0.7pt]
        (\x,\y) circle (2.5pt);
  \foreach \y in {0.35,1.35}
    \fill[occupied] (0.5,\y) circle (3pt);
  \node[occupied,anchor=west] at (0.85,1.98) {$S=[0.3,0.7)\times[0,\infty)$};
  \node at (1.5,-0.52) {$\tau=(0.5,0.35)$};
  \node at (1.5,-0.82) {$\Psi(M_{G,\tau})=(1,1,0,0,0,0)$};
\end{tikzpicture}
\end{minipage}\hfill
\begin{minipage}[t]{0.49\textwidth}
\centering
\textbf{(b) Translation space}\\[6pt]
\begin{tikzpicture}[x=3.3cm,y=3cm,>=Stealth,font=\small]
  \fill[support] (0.3,0) rectangle (0.7,1);
  \draw[gridcolor] (0,0) rectangle (1,1);
  \draw[occupied,dashed] (0.3,0)--(0.3,1);
  \draw[occupied,dashed] (0.7,0)--(0.7,1);
  \draw[->] (-0.05,0)--(1.15,0) node[right] {$\tau_1$};
  \draw[->] (0,-0.04)--(0,1.14) node[above] {$\tau_2$};
  \node[below left] at (0,0) {$0$};
  \foreach \x in {0.3,0.7,1}
    \draw (\x,0.02)--(\x,-0.02) node[below] {$\x$};
  \draw (0.02,1)--(-0.02,1) node[left] {$1$};
  \node[occupied] at (0.5,0.67) {$\tau_1\in[0.3,0.7)$};
  \node[occupied] at (0.5,0.49) {$\nu(E)=0.4$};
  \fill[occupied] (0.5,0.35) circle (2pt);
  \node[anchor=west,font=\scriptsize] at (0.53,0.30) {sample in (a)};
  \node at (0.5,-0.27) {$\Pr(0.3\le\tau_1<0.7)=\frac25$};
\end{tikzpicture}
\end{minipage}
\caption{Filled dots are sampled points in the module support;
open dots lie outside it. The shaded region of translation space consists
exactly of the translations for which the occupancy feature is nonzero.}
\label{fig:averaged-occupancy}
\end{figure}
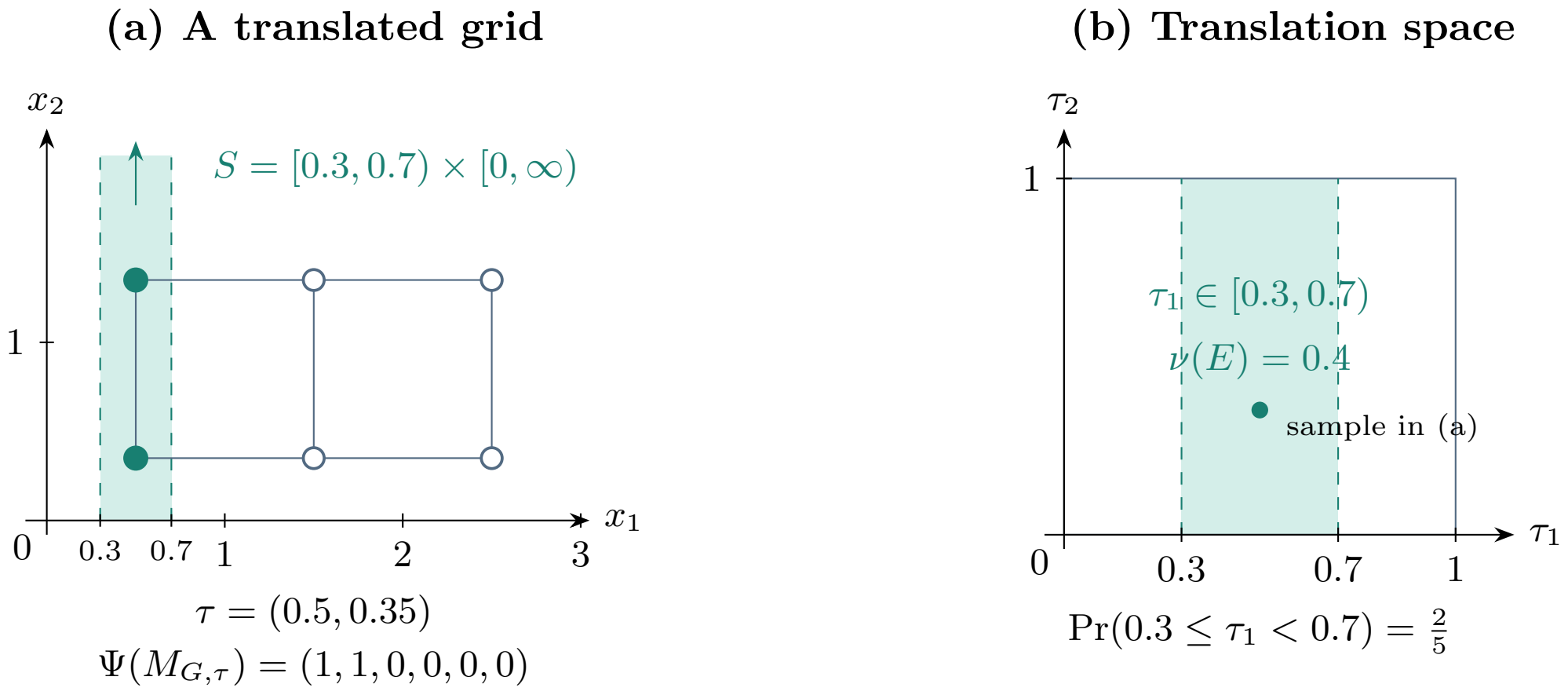

\end{example}

\textbf{Finitely presented $\R^n$-persistence module.} For \(a\in \R^n\), let \(\uparrow a=\{p\in \R^n:a\le p\}\). Denote by \(\kk_{\uparrow a}\) the free module generated at \(a\) which takes the value \(\mathbb{k}\) on \(\uparrow a\) and $0$ elsewhere, with identity maps between comparable pairs in \(\uparrow a\). A persistence module \(M\) is finitely presented \cite{BL23} if it admits an exact sequence
\[
\bigoplus_{j=1}^{t}\kk_{\uparrow b_j}
\xrightarrow{\;\varphi\;}
\bigoplus_{i=1}^{s}\kk_{\uparrow a_i}
\longrightarrow M\longrightarrow 0
\]
with \(s\) and \(t\) finite. The \(a_i\) are the grades of the selected generators, and the \(b_j\) are the grades of the selected relations. Also we have that $\text{coker}(\varphi)\cong M$.

\begin{definition}\label{def:presentation}
A \emph{finite presentation} is a triple $\mathcal{P}=(A;\mathbf a,\mathbf b)$
with $A\in\Bbbk^{s\times t}$, generator grades
$\mathbf a=(a_1,\dots,a_s)$ and relation grades
$\mathbf b=(b_1,\dots,b_t)$ in $\mathbb{R}^n$, that is \emph{admissible}:
$A_{ij}\neq0\Rightarrow a_i\le b_j$. It presents the module
\[
  M_{\mathcal P}=\operatorname{coker}\Bigl(\bigoplus_{j=1}^t\Bbbk_{\uparrow b_j}
  \xrightarrow{\;A\;}\bigoplus_{i=1}^s\Bbbk_{\uparrow a_i}\Bigr).
\]
Two presentations $\mathcal P=(A;\mathbf a,\mathbf b)$ and
$\widetilde{\mathcal P}=(\widetilde A;\tilde{\mathbf a},\tilde{\mathbf b})$
are \emph{compatible} if $A=\widetilde A$, and then
\[
  d^1(\mathcal P,\widetilde{\mathcal P})
  =\sum_{i=1}^s\|a_i-\tilde a_i\|_1+\sum_{j=1}^t\|b_j-\tilde b_j\|_1 .
\]
\end{definition}

\textbf{Visibility of a grade from a grid with a translation.} Fix a grid $G=\prod_{r=1}^n\{t_{r,0},\cdots,t_{r,m_r-1}\}$ with $m_r\geq 1$ for each $r$.  For a grade $x\in\R^n$ and a translation $\tau\in \R^n$, define
\[
\kappa^G_{\tau,r}(x)=\min\{j\in\{0,\ldots,m_r-1\}:
                  x_r\le t_{r,j}+\tau_r\} \text{ for each }1\leq r\leq n
\]
with $\min\varnothing=\infty$. Write
$\kappa^G_\tau(x)=(\kappa^G_{\tau,1}(x),\ldots,\kappa^G_{\tau,n}(x))$ and call
$x$ \emph{visible} if all these coordinates are finite. Then for any $x$, if $x_r>t_{r, m_r-1}+\tau_r$ for some $r$, then $x$ is invisible from the grid $G$ with translation $\tau$.

Consider first a free module $\R^n_{\uparrow x}$, whose
generator has grade $x\in\R^n$. Its sampled-grid module $(\R^n_{\uparrow x})_{G, \tau}$ at
$p\in \prod_{r+1}^n\{0, \ldots, m_r-1\}$ is nonzero precisely when
\[
x_r\le t_{r,p_r}+\tau_r
\qquad\text{for every }r.
\]
Thus, if $x$ is visible, its first nonzero sampled space
occurs at the index
\[
\kappa_{\tau}^G(x)
=
\bigl(\kappa_{\tau,1}(x),\ldots,\kappa_{\tau,n}(x)\bigr).
\]
The sampled module then has one copy of $\kk$ at every
index $p\ge\kappa_\tau(x)$, with identity structure maps.

\begin{lemma}\label{lem:sampling-exact}
Fix a grid $G$ and a translation $\tau$.
\begin{enumerate}
\item[(i)] The functor $M\mapsto M_{G,\tau}$ from $\mathbb{R}^n$-persistence
  modules to $\mathbb{Z}^n$-persistence modules is exact.
\item[(ii)] $(\Bbbk_{\uparrow x})_{G,\tau}\cong R(-\kappa^G_\tau(x))$ if $x$
  is visible, and $(\Bbbk_{\uparrow x})_{G,\tau}=0$ otherwise. If $x\le y$
  are both visible, the canonical map
  $\Bbbk_{\uparrow y}\to\Bbbk_{\uparrow x}$ is sent to multiplication by
  $u^{\kappa^G_\tau(y)-\kappa^G_\tau(x)}$.
\item[(iii)] For an admissible presentation $(A;\mathbf a,\mathbf b)$ of $M$,
  the following sequence is exact:
  \[
    F_{1,G,\tau}\xrightarrow{\varphi_{G,\tau}}F_{0,G,\tau}\to V(M_{G,\tau})\to0 .
  \]
\end{enumerate}
\end{lemma}

\begin{proof}
Let $\pi\colon\mathbb{N}^n\to\mathbb{R}^n$,
$\pi(p)=(t_{r,\min(p_r,m_r-1)}+\tau_r)_{r=1}^n$, which is order-preserving.
By (2.3), $M_{G,\tau}$ is the restriction of $M$ along $\pi$, extended by
zero from  $\mathbb{N}^n\subseteq\mathbb{Z}^n$. Restriction along
an order-preserving map is computed pointwise and is therefore exact, and
extension by zero from $\N^n$ is exact. And this proves (i).

For (ii), let $p\in\mathbb{N}^n$. Since the levels $t_{r,j}$ increase in $j$,
we have $x_r\le t_{r,\min(p_r,m_r-1)}+\tau_r$ if and only if
$\min(p_r,m_r-1)\ge\kappa_{\tau,r}(x)$, that is, $p_r\ge\kappa_{\tau,r}(x)$
when $\kappa_{\tau,r}(x)$ is finite, and never otherwise. Hence
$(\Bbbk_{\uparrow x})_{G,\tau}$ is $\Bbbk$ exactly on
$\kappa^G_\tau(x)+\mathbb{N}^n$ (and $0$ if $x$ is invisible), with identity
structure maps, which is $R(-\kappa^G_\tau(x))$. The canonical map
$\Bbbk_{\uparrow y}\to\Bbbk_{\uparrow x}$ is the identity wherever both are
nonzero; after sampling it is the inclusion of the free module generated in
degree $\kappa^G_\tau(y)$ into the one generated in degree
$\kappa^G_\tau(x)$, i.e.\ multiplication by
$u^{\kappa^G_\tau(y)-\kappa^G_\tau(x)}$.

Part (iii) follows: by (i), sampling preserves exactness of
$\bigoplus_j\Bbbk_{\uparrow b_j}\to\bigoplus_i\Bbbk_{\uparrow a_i}\to M\to0$,
and by (ii) it turns its terms and map into $F_{1,G,\tau}$, $F_{0,G,\tau}$ and
$\varphi_{G,\tau}$, the summands with invisible grades becoming zero.
\end{proof}

Now we construct a finite graded presentation of the multigraded $R$-module associated with the sampled grid module. This construction uses the original presentation matrix and rounds its generator and relation grades to grid indices. Let $\mathcal P=(A;\mathbf a,\mathbf b)$ be an admissible
finite presentation of the module $M_{\mathcal P}$, and fix a grid
$G$ and a translation $\tau$. Define the visible index sets
\[
I_\tau=\{i:\kappa_\tau(a_i)\in\N^n\},
\qquad
J_\tau=\{j:\kappa_\tau(b_j)\in\N^n\}.
\]
Over $R=\kk[u_1,\ldots,u_n]$, consider the finite graded
free modules
\[
F_{0,G,\tau}
=\bigoplus_{i\in I_\tau}R(-\kappa_\tau(a_i)),
\qquad
F_{1,G,\tau}
=\bigoplus_{j\in J_\tau}R(-\kappa_\tau(b_j)).
\]
Let $e_i$ and $f_j$ denote their standard homogeneous
generators, respectively. Define a graded $R$-linear map
\[
\varphi_{G,\tau}:F_{1,G,\tau}\longrightarrow F_{0,G,\tau}
\]
by
\[
\varphi_{G,\tau}(f_j)
=
\sum_{\substack{i\in I_\tau\\A_{ij}\ne0}}
A_{ij}\,
u^{\kappa_\tau(b_j)-\kappa_\tau(a_i)}e_i,
\qquad
u^d=\prod_{r=1}^n u_r^{d_r}.
\]
Admissibility and monotonicity of $\kappa_\tau$ imply
\[
A_{ij}\ne0
\quad\Longrightarrow\quad
\kappa_\tau(a_i)\le\kappa_\tau(b_j)
\]
whenever $j\in J_\tau$; in particular, such an $i$ belongs
to $I_\tau$. Hence every monomial has nonnegative
exponents, and each summand in $\varphi_{G,\tau}(f_j)$
has degree $\kappa_\tau(b_j)$.

The resulting sequence
\[
F_{1,G,\tau}
\xrightarrow{\;\varphi_{G,\tau}\;}
F_{0,G,\tau}
\longrightarrow V((M_{\mathcal P})_{G,\tau})
\longrightarrow 0
\]
is exact by Lemma~\ref{lem:sampling-exact} and therefore gives a finite
graded presentation of the sampled module in polynomial
form. Its degrees and monomial exponents refer to grid
indices, rather than distances in the original parameter
space. Note that this presentation need not be minimal.

\begin{lemma}\label{lem:bounded-feature}
Let $\nu$ be a Borel probability measure on $\mathbb{R}^n$, let
$E\subseteq\mathbb{R}^n$ be Borel, and let
$\Phi_1,\Phi_2\colon\mathbb{R}^n\to[0,C]^m$ be Borel maps with
$\Phi_1=\Phi_2$ on $\mathbb{R}^n\setminus E$. Then
\[
  \Bigl\|\int\Phi_1\,d\nu-\int\Phi_2\,d\nu\Bigr\|_2\le C\sqrt m\,\nu(E).
\]
\end{lemma}

\begin{proof}
For each coordinate $r$, $|(\Phi_1)_r-(\Phi_2)_r|\le C\mathbf 1_E$, so the
$r$-th coordinates of the integrals differ by at most $C\nu(E)$. Then the result follows from taking the
Euclidean norm over the $m$ coordinates.
\end{proof}

Let $\nu$ be the probability distribution of the translation
$\tau=(\tau_1,\ldots,\tau_n)\in\R^n$. For each coordinate $r$,
let $\nu_r$ denote its marginal distribution, defined by
\[
\nu_r(B)=\nu\bigl(\{\tau\in\R^n:\tau_r\in B\}\bigr)
\]
for every Borel set $B\subseteq\R$. For each $r=1, \ldots, n$, we say that the translation $\tau$ has marginal density bounded by $\rho_r$ if $\nu_r$
has a density $f_r$ with respect to Lebesgue measure such that
\[
0\le f_r(t)\le\rho_r \text{ for almost every }t\in\R.
\]
Therefore if $\tau$ has marginal density bounded by $\rho_r$ at coordinate $r$, then 
$
\nu\bigl(\{\tau:\tau_r\in I\}\bigr)
=\nu_r(I)
=\int_I f_r(t)\,dt
\le\rho_r|I|$  for every interval $I\subseteq\R$, 
where $|I|$ denotes the length of $I$.

For compatible  presentations
\(
\mathcal P=(A;\mathbf a,\mathbf b),
\) and \(
\widetilde{\mathcal P}=(A;\widetilde{\mathbf a},\widetilde{\mathbf b}), 
\), we define 
\[
\Lambda(\mathcal P,\widetilde{\mathcal P})=
\sum_{r=1}^n\rho_rm_r
\left(\sum_{i=1}^s|a_{i,r}-\widetilde a_{i,r}|
     +\sum_{j=1}^t|b_{j,r}-\widetilde b_{j,r}|\right).
\]

\begin{theorem}%
\label{thm:presentation-coupling}
Let $\mathcal P$ and $\widetilde{\mathcal P}$ be compatible admissible
presentations of $M$ and $N$.  Let $\nu$ have marginal densities bounded by
$\rho_1,\dots,\rho_n$, $G=\prod_{r=1}^n\{t_{r,0},\cdots,t_{r,m_r-1}\}$ with $m_r\geq 1$ for each $r$ and $\Psi$ be a feature rule with values in $[0,C]^m$. 
Then, 
\begin{equation}\label{eq:presentation-coupling}
\|\overline\Psi_{G,\nu}(M)-\overline\Psi_{G,\nu}(N)\|_2
\le C\sqrt m\,\Lambda(\mathcal P,\widetilde{\mathcal P}).
\end{equation}
\end{theorem}

\begin{proof}
For each translation $\tau\in\mathbb R^n$, define
\[
\Phi_M(\tau)=\Psi(M_{G,\tau}),
\qquad
\Phi_N(\tau)=\Psi(N_{G,\tau}).
\]

To construct the sampled-modules $M_{G,\tau}$ and $N_{G,\tau}$, we check which generators and
relations are present at the translated grid point $\tau$. Since $M$ and $N$ are finitely presented, this requires only
finitely many inequalities of the form
\[
x_r\le t_{r,k}+\tau_r,
\]
where $x$ is a generator or relation grade in either presentation.
Each inequality defines a Borel set of translations. Grouping
translations for which all these inequalities sharing the same truth
values partitions $\mathbb R^n$ into finitely many Borel sets. Within each such set, for every fixed grid vertex $g\in G$,
the collection of generators and relations present at $g+\tau$
does not change as $\tau$ varies. Within each such set, the sampled presentation matrices
and their row and column grades are unchanged. Hence the
sampled modules are constant up to isomorphism, and the
isomorphism-invariant feature values are constant. Thus both functions are measurable. Also because $\Phi_M$ and $\Phi_N$ are both bounded and  $\nu$ is a probability measure, both functions are
integrable with respect to $\nu$, i.e. both averages $\overline{\Psi}_{G,\nu}(M)$ and $\overline\Psi_{G,\nu}(N)$ exist.  

Now we let $x,\widetilde x$ be corresponding generator or relation grades.
For each coordinate $1\leq r\leq n$ and grid level $t_{r,k}$, we define that $
E(x,\widetilde x;r,k)
=
\left\{
\tau:
\mathbf{1}_{\{x_r\le t_{r,k}+\tau_r\}}
\ne
\mathbf{1}_{\{\widetilde x_r\le t_{r,k}+\tau_r\}}
\right\}.
$
If $x_r\le\widetilde x_r$, $\tau\in E(x,\widetilde x;r,k)$ exactly when $
x_r\le t_{r,k}+\tau_r<\widetilde x_r.$
Thus, for either ordering of $x_r$ and $\widetilde x_r$, we define
\[
E(x,\widetilde x;r,k)
=
\left\{
\tau:
\tau_r\in
[\min(x_r,\widetilde x_r)-t_{r,k},
 \max(x_r,\widetilde x_r)-t_{r,k})
\right\}.
\]
This interval has length $|x_r-\widetilde x_r|$. Since the marginal density of $\nu$ bounded by $\rho_r$,  
$
\nu\bigl(E(x,\widetilde x;r,k)\bigr)
\le \rho_r|x_r-\widetilde x_r|.$

Then we define that 
\[
E=
\bigcup_{r=1}^n\bigcup_{k=0}^{m_r-1}
\left(
\bigcup_{i=1}^s E(a_i,\widetilde a_i;r,k)
\;\cup\;
\bigcup_{j=1}^t E(b_j,\widetilde b_j;r,k)
\right).
\]
We fix $\tau\notin E$. For every pair of corresponding generator/relation grades
$x,\widetilde x$, every coordinate $r$, and every grid level $t_{r, k}$,
\[
x_r\le t_{r,k}+\tau_r
\quad\Longleftrightarrow\quad
\widetilde x_r\le t_{r,k}+\tau_r.
\]
Therefor, $
\kappa_{\tau,r}(x)=\kappa_{\tau,r}(\widetilde x).$
Consequently, corresponding grades share the same visibility status
and when they are visible, they have the same rounded grades. The sampled presentation construction therefore deletes the same
rows and columns from the common scalar matrix $A$. The remaining
row and column grades agree, and every remaining nonzero entry satisfies
\[
A_{ij}u^{\kappa_\tau(b_j)-\kappa_\tau(a_i)}
=
A_{ij}u^{\kappa_\tau(\widetilde b_j)
                  -\kappa_\tau(\widetilde a_i)}.
\]
Thus the two sampled presentations coincide, so their cokernel
diagrams are isomorphic, i.e. $M_{G,\tau}\cong N_{G,\tau}.$
Since $\Psi$ is isomorphism-invariant, it follows that
\[
\Phi_M(\tau)=\Phi_N(\tau)
\text{ for all }\tau\notin E.
\]

Also, 
\begin{align*}
\nu(E)
&\le
\sum_{r=1}^n\sum_{k=0}^{m_r-1}
\rho_r
\left(
\sum_{i=1}^s|a_{i,r}-\widetilde a_{i,r}|
+
\sum_{j=1}^t|b_{j,r}-\widetilde b_{j,r}|
\right)\\
&=
\sum_{r=1}^n\rho_rm_r
\left(
\sum_{i=1}^s|a_{i,r}-\widetilde a_{i,r}|
+
\sum_{j=1}^t|b_{j,r}-\widetilde b_{j,r}|
\right)
=\Lambda (\mathcal P, \widetilde{\mathcal P}).
\end{align*}

Finally, since $\Phi_M(\tau),\Phi_N(\tau)\in[0,C]^m$,
\begin{align*}
\|\overline\Psi_{G,\nu}(M)-\overline\Psi_{G,\nu}(N)\|_2
&=
\left\|\int_{\R^n}(\Phi_M(\tau)-\Phi_N(\tau))\,d\nu(\tau)\right\|_2\\
&\le C\sqrt m\,\nu(E)\\
&\le C\sqrt m\,\Lambda (\mathcal P, \widetilde{\mathcal P}).
\end{align*}
\end{proof}

\textbf{$\ell_1$-distance of presentations.} Let $\mathcal P=(A;\mathbf a,\mathbf b)$ and $
\widetilde{\mathcal P}=(A;\widetilde{\mathbf a}, \widetilde{b})$ be admissible presentations with same matrix $A$, here, $\mathbf a =(a_1, \ldots, a_s)$ and $\mathbf b=(b_1, \ldots, b_t )$ with $a_i=(a_{i, 1}, \ldots , a_{i, r})\in \R^n$,  $b_j=(b_{j, 1}, \ldots , b_{j, r})\in \R^n$ for $1\leq i\leq s$ and $1\leq j\leq t$ and $\widetilde{\mathbf a}$, $\widetilde{\mathbf b}$ are similarly defined. We call such pair of presentations compatible. We define   $d^1(\mathcal P,\widetilde{\mathcal P})=
\sum_{i=1}^s\sum_{r=1}^n|a_{i,r}-\widetilde a_{i,r}|
+\sum_{j=1}^t\sum_{r=1}^n|b_{j,r}-\widetilde b_{j,r}|$. For each pair of persistence module $M, N$, we define as in \cite[Section~3.1]{BjL21}  that \[\widehat d_{\mathcal I}^1 (M, N) =\inf\{d^1(\mathcal P, \widetilde{\mathcal P}): \mathcal P, \widetilde{\mathcal P} \text{ are compatible presentations of } M, N \text{ respectively}.\}\] 
We denote the infimum of empty set to be $\infty$. Then for any pair of finitely presented modules $M, N$,  the distance $d_{\mathcal I}^1(M, N)$ is defined to be \[d_{\mathcal I}^1(M,N)=\inf_{M=Q_0, \ldots, Q_k=N} \sum_{j=1}^k \widehat{d}_{\mathcal I}^1 (Q_{j-1}, Q_j).\]

\begin{corollary}
\label{cor:presentation-distance}
Let $\nu$ be a Borel probability measure on $\mathbb R^n$ whose
$r$-th marginal has density bounded by $\rho_r$.
Fix a grid $
G=\prod_{r=1}^n\{t_{r,0},\ldots,t_{r,m_r-1}\},
 m_r\ge1,$
and let $\Psi$ be an isomorphism-invariant feature rule taking
values in $[0,C]^m$ on sampled-grid modules from
finitely presented persistence modules. Let
$ L_{G,\nu}=\max_{1\le r\le n}(\rho_rm_r). $
Then, for any finitely presented persistence modules $M$ and $N$,
\begin{equation}\label{eq:presentation-distance}
\|\overline\Psi_{G,\nu}(M)-\overline\Psi_{G,\nu}(N)\|_2
\le C\sqrt m\, L_{G,\nu}d_{\mathcal I}^1(M,N).
\end{equation}
\end{corollary}

\begin{proof}%

First, let $\mathcal P$ and $\widetilde{\mathcal P}$ be any
compatible presentations of $M$ and $N$. Since
$\rho_rm_r\le L_{G, \nu}$ for every coordinate $r$, the definition of
$\Lambda$ yields that
\[
\Lambda_{M,N}(\mathcal P,\widetilde{\mathcal P})
\le L_{G, \nu} \cdot d^1(\mathcal P,\widetilde{\mathcal P}).
\]
Applying~Theorem~\ref{thm:presentation-coupling}, we obtain
\[
\|\overline\Psi_{G,\nu}(M)-\overline\Psi_{G,\nu}(N)\|_2
\le C\sqrt m\cdot L_{G, \nu}\cdot d^1(\mathcal P,\widetilde{\mathcal P}).
\]
The left-hand side depends only on the persistence module $M$ and $N$; and hence  taking the infimum over all
compatible presentations, we obtain 
\[
\|\overline\Psi_{G,\nu}(M)-\overline\Psi_{G,\nu}(N)\|_2
\le C\sqrt m\,L_{G,\nu}\,\widehat d_{\mathcal I}^{\,1}(M,N).
\]
If no compatible pair exists, the right-hand side is infinite
and this inequality is automatic.

Next, consider any finite chain of finitely presented modules with
\[
M=Q_0,Q_1,\ldots,Q_\ell=N.
\]
Then, 
\begin{align*}
\|\overline\Psi_{G,\nu}(M)-\overline\Psi_{G,\nu}(N)\|_2
&\le \sum_{j=1}^{\ell}
       \|\overline\Psi_{G,\nu}(Q_{j-1})-\overline\Psi_{G,\nu}(Q_j)\|_2\\
&\le C\sqrt m\,L_{G, \nu}
       \sum_{j=1}^{\ell}
       \widehat d_{\mathcal I}^{\,1}(Q_{j-1},Q_j).
\end{align*}
By definition, $d_I^1(M,N)$ is the infimum of these sums over
all such chains. Hence
\[
\|\overline\Psi_{G,\nu}(M)-\overline\Psi_{G,\nu}(N)\|_2
\le C\sqrt m\,L_{G,\nu}\,d_{\mathcal I}^1(M,N).
\]\end{proof}

\textbf{From filtrations to averaged-feature stability.} Theorem~\ref{thm:presentation-coupling} can also be used to study
changes in filtrations of a simplicial complex. For $H_0$ persistence modules of such filtrations, each vertex gives a generator, and each edge gives
a relation of its two endpoints. Two filtrations of
the same complex therefore have presentations with the same
scalar incidence matrix; only the grades attached to the
vertices and edges change. These presentations are compatible,
so that  Theorem~\ref{thm:presentation-coupling} applies directly. In the following we first explain this
application, then extend the same argument to every homology
degree.

Let $K$ be a fixed finite simplicial complex with a $\R^n$-filtration map $\alpha$. For $H_0$, the chain complex gives a presentation
\[
C_1(K^\alpha;\kk)
\xrightarrow{\partial_1}
C_0(K^\alpha;\kk)
\longrightarrow H_0(K^\alpha;\kk)
\longrightarrow0.
\]
In this representation, the generators correspond to vertices, and the relations
correspond to edges. Fix an ordering of the vertices and edges
and an orientation for each edge. The scalar incidence matrix
then records only the endpoints and orientations of the edges.
Changing the filtration $\alpha$ only changes the attached vertex and edge grades. So the scalar matrix remains unchanged.

Consequently, any two face-monotone grade assignments
$\alpha,\widetilde\alpha$ on $K$ give compatible incidence
presentations $\mathcal P_\alpha$ and $\mathcal P_{\widetilde\alpha}$. For these presentations, the quantity $\Lambda(\mathcal P_\alpha, \mathcal P_{\widetilde\alpha})$
in Theorem~\ref{thm:presentation-coupling} is
\[
\Lambda(\mathcal P_\alpha, \mathcal P_{\widetilde\alpha})
=
\sum_{r=1}^n\rho_rm_r
\sum_{\sigma\in K_0\cup K_1}
|\alpha_r(\sigma)-\widetilde\alpha_r(\sigma)|, 
\]
where $K_i$ is the collection of $i$-simplices for any $i$.

For higher homology, the boundary map into all $q$-chains does not generally present $H_q$, because the homology \(
H_q=\ker\partial_q/\operatorname{im}\partial_{q+1}
\)
requires us to restrict to cycles before imposing the relations from boundary. We therefore compare the sampled filtrations directly. The following result uses the same comparison and coupling argument as the presentation theorem, with simplex birth grades in place of generator and relation grades.

\begin{corollary}%
\label{cor:filtration-coupling}
Fix a finite simplicial complex $K$, a field $\kk$, a homology
degree $q\ge0$, and a finite grid
$G=\prod_{r=1}^n T_r,
T_r=\{t_{r,0},\ldots,t_{r,m_r-1}\},
 m_r\ge1.$

Let $\alpha=(\alpha_1, \ldots, \alpha_n)$ and $\widetilde\alpha=(\widetilde\alpha_1, \ldots, \widetilde\alpha_n)$ be $\R^n $-filtrations of the complex $K$ and $\nu$ be a Borel probability measure on $\mathbb R^n$ whose
$r$-th marginal has density bounded by $\rho_r$.

Let $\Psi$ be an isomorphism-invariant feature rule taking
values in $[0,C]^m$ on sampled-grid modules on the grid $G$ with translation $\tau$.  Then, 
\begin{equation}\label{eq:filtration-coupling}
\|\overline \Psi_{G,\nu}(H_q(K^\alpha;\kk))-\overline\Psi_{G,\nu}(H_q(K^{\widetilde\alpha};\kk))\|_2
\le
C\sqrt m 
\sum_{r=1}^n\rho_rm_r
\sum_{\sigma\in K_q\cup K_{q+1}}
|\alpha_r(\sigma)-\widetilde\alpha_r(\sigma)|.
\end{equation}

\end{corollary}

\begin{proof} For simplicity, we let $M=H_q(K^\alpha;\kk)$ and $N=H_q(K^{\widetilde\alpha};\kk)$. 
And we  denote $$\xi=\sum_{r=1}^n\rho_rm_r\cdot\big(
\sum_{\sigma\in K_q\cup K_{q+1}}
|\alpha_r(\sigma)-\widetilde\alpha_r(\sigma)|\big).$$

For a fixed translation $\tau$, let $E$ be the even that the comparisons $\alpha_r(\sigma)\le t_{r,j}+\tau_r$ and $
\widetilde\alpha_r(\sigma)\le t_{r,j}+\tau_r$ return different truth values  for any choice of $\sigma\in K_q\cup K_{q+1}$, $r=1, \ldots, n$, and $j=0, \ldots, m_r-1$. Applying a similar argument as in  the proof of Theorem~\ref{thm:presentation-coupling}, we obtain  that  $\nu(E)\le\xi$.

We next show that $\Psi(M_{G, \tau})=\Psi(N_{G,\tau})$ for any  $\tau\notin E$.
Fix a translation $\tau\notin E$ and a grid vertex $g\in G$. A simplex
$\sigma$ is present in $K^\alpha_{g+\tau}$ precisely when
\[
\alpha_r(\sigma)\le g_r+\tau_r
\qquad\text{for every }r.
\]
All these comparisons agree with the corresponding
comparisons for the filtration $\widetilde\alpha$. Thus
$K^\alpha(g+\tau)$ and $K^{\widetilde\alpha}(g+\tau)$
contain exactly the same $q$-simplices and $(q+1)$-simplices. Because $K^\alpha(g+\tau)$ is a subcomplex of $K$, the boundary of a
$q$-chain supported on it is again supported on it. Hence the cycle and
boundary spaces, and therefore $H_q$, depend only on its $q$- and
$(q+1)$-simplices, and not on its $(q-1)$-simplices. Their cycle and boundary spaces agree inside the fixed ambient chain complex of $K$, since
\[
Z_q(L)=C_q(L)\cap\ker\partial_q^K,
\qquad B_q(L)=\partial_{q+1}^K C_{q+1}(L).
\]
The structure maps are induced by the same ambient inclusions.
Thus the entire sampled homology diagrams agree, and
$\Psi(M_{G,\tau})=\Psi(N_{G,\tau})$ for every $\tau\notin E$.

Consequently,
\begin{align*}
\|\overline\Psi_{G,\nu}(M)
  -\overline\Psi_{G,\nu}(N)\|_2
&=
\left\|\int_{\mathbb R^n}(\Psi(M_{G, \tau})-\Psi(N_{G, \tau}))\,d\nu(\tau)\right\|_2\\
&\le C\sqrt m\,\nu(E)\\
&\le C\sqrt m\,\xi,
\end{align*}
which finishes the proof.
\end{proof}

Bjerkevik--Lesnick~\cite[Theorem~1.9(i)]{BjL21}
establish stability of the presentation distance $d_{\mathcal I}^1$ between
persistent homology modules for $\R^n$-filtrations with $n\leq 2$.
Corollary~\ref{cor:filtration-coupling} instead bounds differences
between averaged features of sampled homology modules for
every $n\ge1$, assuming bounded isomorphism-invariant features
and a translation law with bounded marginal densities.

\section{Multigraded Betti measures on the full lattice}\label{sec:full_lattice}

In this section, we sample a persistence module $M$ on the  translated
 lattice
$G_{s,\tau}=\tau+s\mathbb Z^n, s>0$, with the translation $\tau$ being uniformly distributed on $[0,s)^n$. For each translation $\tau$, the sampled module is given by
$M_{s,\tau}(z)=M(sz+\tau)$ for $z\in\mathbb Z^n$. In each
resolution degree, we average its Betti count at index $z$ over the translation 
$\tau$ with uniform distribution on $[0, s)^n$  and place the resulting mass at the  lattice point $sz$. We study  the stability and recovery of multigraded Betti
data obtained by averaging over translations of the bi-infinite sampling lattice.

For \emph{stability}, we fix $s$ and ask how much these measures
change when $M$ changes. We bound the change in total variation
by the presentation distance $d_I^1$ times a constant of order
$1/s$. This bound holds for the generator measure in any number
of parameters and for every resolution degree in two parameters.

For \emph{recovery}, we fix a module $M$ with a finite minimal
free resolution and let $s\downarrow0$. Sufficiently fine sampling
preserves the total Betti count in each degree, and each averaged
Betti measure converges in Wasserstein distance to the corresponding
original Betti measure of $M$.

We also write $\R^n_{\uparrow a}$ for the free persistence module beginning at $a$. Now assume that $M$ has a finite minimal free resolution by these modules,
\[
0\longrightarrow F_m\xrightarrow{d_m}\cdots
\xrightarrow{d_1}F_0\longrightarrow M\longrightarrow0,
\qquad
F_i=\bigoplus_a (\R^n{\uparrow a})^{\beta_{i,a}(M)}.
\]
Fix homogeneous bases, and define the integer-valued measure $
\mu_i(M)=\sum_a\beta_{i,a}(M)\delta_a$ on $\R^n$. Here $\delta_a$ is the Dirac measure at $a$, defined by $\delta_a(B)=\mathbf1_{\{a\in B\}}$ for every Borel set $B$. Let  $B_i(M)=\mu_i(M)(\R^n)$.

Let $A_i$ be the scalar matrix representing the differential
$d_i:F_i\to F_{i-1}$ in the chosen homogeneous bases.
Suppose column $j$ corresponds to the summand $\R^n_{\uparrow a}$
and row $k$ to the summand $\R^n_{\uparrow b}$.
If $(A_i)_{kj}\ne 0$, then $b\le a$. When $a=b$, a nonzero
entry represents an isomorphism between the two summands, so
the pair can be cancelled. Thus, in a minimal resolution, the
same grade may occur in both $F_i$ and $F_{i-1}$, but every
entry whose row and column have that grade must be zero.

\subsection{Stability of multigraded Betti measures.}
\label{sec:unclipped-generators}
Let $M$ be an $\R^n$-persistence module with a finite minimal free resolution. Fix an $s>0$ and an anchor point $\mathbf{o}\in\R^n$. The  sampled grid module $M_{s, \tau}^{\mathbf{o}}$ on the entire lattice
$\mathbf o+s\Z^n+\tau$ is defined by $
 M^{\mathbf{o}}_{s,\tau}(z)=M(\mathbf{o}+sz+\tau)$ for $z\in \Z^n$ with the structure maps induced from $M$. Hence  $M^{\mathbf{o}}_{s,\tau}$ is a $\Z^n$-persistence module and we let $V( M^{\mathbf{o}}_{s,\tau})$ be the associated \(\mathbb Z^n\)-graded $R$-module with \(R=\kk[u_1,\ldots,u_n]\).    We define that  $\Z^n$-indexed integer-valued array  $ b^{\mathbf{o}}_{i, s}(M,\tau)=\bigl(\beta_{i,z}(V(M^{\mathbf{o}}_{s,\tau}))\bigr)_{z\in\Z^n}$ for each $i$  and the averaged anchored generator measure on $\R^n$ by 
\[
 \overline\mu^{s,\mathbf{o}}_i(M)
 =\sum_{z\in\Z^n}\E_\tau[ b^{\mathbf{o}}_{i, s}(M,\tau)_z]\,\delta_{\mathbf{o}+sz}.
\]
We denote \(b^\mathbf o_{i, s}\) by $b_{i, s}$, $M_{s, \tau}^{\mathbf{o}}$ by $M_{s, \tau}$,  and $\mu^{s,\mathbf{o}}$ by $\mu^s$ when $\mathbf o$ is the origin of $\R^n$.   For a signed measure supported at the anchors $\mathbf{o}+sz$, its
total variation norm is
\[
\left\|\sum_{z\in\Z^n}v_z\delta_{\mathbf{o}+sz}\right\|_{\rm tv}
=\sum_z|v_z|.
\]
For a $\Z^n$-graded $R$-module $V$, define
$T_i(V)=\sum_{z\in\Z^n}\beta_{i,z}(V)$.

Next we show that for any $s$ and anchor $\mathbf{o}$, the expected values of the features $b_{0, s}^{\mathbf{o}}$ and $T_0$ of $\R^n$-persistence modules on the sampled-grid $\mathbf{o}+s\Z^n+\tau$ are stable under the $\ell_1$-norms. The next two lemmas are needed for the proof of the main result.  

\begin{lemma}\label{lem:rank-perturbation}
Fix $\ell\ge0$, integers $N_0,\dots,N_\ell\ge0$ and scalar matrices
$A_i\in\Bbbk^{N_{i-1}\times N_i}$ for $1\le i\le\ell$ with  $A_0$ and
$A_{\ell+1}$ being empty matrices. An \emph{index assignment} is a tuple
$\iota=(\iota_0,\dots,\iota_\ell)$ of maps
$\iota_i\colon\{1,\dots,N_i\}\to\mathbb{Z}^n$. For $z\in\mathbb{Z}^n$ define
$I_{i,z}=\iota_i^{-1}(z)$ and
\[
  h_{i,z}(\iota)=|I_{i,z}|-\operatorname{rank}A_i[I_{i-1,z},I_{i,z}]
  -\operatorname{rank}A_{i+1}[I_{i,z},I_{i+1,z}],
  \qquad h_i(\iota)=\bigl(h_{i,z}(\iota)\bigr)_{z\in\mathbb{Z}^n}.
\]

Then, 

\begin{enumerate}
\item[(i)] If $\iota'$ agrees with $\iota$ except at one index of degree $j$,
  then $\|h_i(\iota)-h_i(\iota')\|_1\le2$ for $i\in\{j-1,j,j+1\}$ and
  $h_i(\iota)=h_i(\iota')$ for all other $i$. For $j\in\{0,1\}$,   $\bigl|\sum_z\bigl(h_{0,z}(\iota)-h_{0,z}(\iota')\bigr)\bigr|\le1$.
\item[(ii)] If $\iota$ and $\iota'$ differ at $W_j$ indices of degree $j$ for
  each $j$, then, with $W_{-1}=W_{\ell+1}=0$,
  \[
    \|h_i(\iota)-h_i(\iota')\|_1\le2\,(W_{i-1}+W_i+W_{i+1}),
    \qquad
    \Bigl|\sum_z\bigl(h_{0,z}(\iota)-h_{0,z}(\iota')\bigr)\Bigr|\le W_0+W_1 .
  \]
\end{enumerate}
\end{lemma}

\begin{proof}To prove (i), we assume that the index moves from $z$ to $z'\neq z$. Only $I_{j,z}$ and
$I_{j,z'}$ change, each by one element, and removing or adding one row or
column changes the rank of a matrix by $0$ or $1$. Hence only the entries
$h_{i,z}$ and $h_{i,z'}$ with $|i-j|\le1$ can change. For $i=j$, the entry at
$z$ changes by $-1+\varepsilon_1+\varepsilon_2$ and the entry at $z'$ by
$1-\varepsilon_1'-\varepsilon_2'$, with all $\varepsilon\in\{0,1\}$; both
changes lie in $\{-1,0,1\}$. For $i=j\pm1$, each of the two entries changes
by a single rank change, again in $\{-1,0,1\}$. So
$\|h_i(\iota)-h_i(\iota')\|_1\le2$.

For the total in degree $0$, only $A_1$ is adjacent to degree $0$. If $j=0$, the changes are $-1+\varepsilon$ at $z$ and $1-\varepsilon'$ at $z'$; if $j=1$, they are $\varepsilon$ at $z$ and $-\varepsilon'$ at $z'$. In both cases the sum lies in $\{-1,0,1\}$.

For (ii), by changing the differing indices one at a time, we get a sequence of  assignments
$\iota=\iota^{(0)},\allowbreak\iota^{(1)},\allowbreak\dots,\allowbreak\iota^{(W)}=\iota'$ with
$W=\sum_jW_j$. Then we apply (i) at every step and the results follow from summing the bounds from part (i) and using the triangle inequality.
\end{proof}

\begin{lemma}\label{lem:betti-from-resolution}
Let $0\to F_\ell\to\dots\to F_0\to M\to0$ be a free resolution, not
necessarily minimal, with $F_i=\bigoplus_{k=1}^{N_i}\Bbbk_{\uparrow x_{i,k}}$
and scalar matrices $A_i$ in these bases. Fix $s>0$, $\mathbf o\in\mathbb{R}^n$,
$\tau\in\mathbb{R}^n$, and let $\iota_i(k)=\kappa^G_\tau(x_{i,k})$ be the
rounded indices on the lattice $G=\mathbf o+s\mathbb{Z}^n$ with translation $\tau$. Then
$h_{i,z}(\iota)=\beta_{i,z}\bigl(V(M^\mathbf o_{s,\tau})\bigr)$ for all $i$ and $z$.
\end{lemma}

\begin{proof} By Lemma~\ref{lem:sampling-exact}, 
sampling is exact, so the sampled complex is a free resolution of
$V(M^o_{s,\tau})$ in which $\Bbbk_{\uparrow x}$ becomes $R(-\kappa^G_\tau(x))$.
After tensoring with $\Bbbk=R/(u_1,\dots,u_n)$, the degree-$z$ part of the
$i$-th term has basis indexed by $I_{i,z}$, and its differential is
$A_i[I_{i-1,z},I_{i,z}]$, since an entry joining summands with different
rounded indices carries a positive power of some $u_r$. Rank--nullity gives
$\dim H_i=h_{i,z}(\iota)$. %
\end{proof}

\begin{theorem}%
\label{thm:unclipped-beta0}
Let $M$ and $N$ be finitely presented $\R^n$-persistence modules over a  field $\kk$. Fix an $s>0$ and a point $\mathbf{o} \in \R^n$.  Suppose that the translation $\tau$ is uniformly distributed on $[0, s)^n$.  Then, 
\begin{align}
 \E_\tau\|b^{\mathbf{o}}_{0, s}(M,\tau)-b^{\mathbf{o}}_{0,s}(N,\tau)\|_1
 &\le \frac{2}{s}d_{\mathcal I}^1(M,N),
 \label{eq:unclipped-beta0-coupling}\\
 \E_\tau\bigl|T_0(V(M^{\mathbf{o}}_{s,\tau}))-T_0(V(N^{\mathbf{o}}_{s,\tau}))\bigr|&
 \le \frac{1}{s}d_{\mathcal I}^1(M,N).
 \label{eq:unclipped-beta0-total}
\end{align}

\end{theorem}

\begin{proof} We assume that \(d_{\mathcal I}^1(M,N)<\infty\). The results clearly hold otherwise.  To simplify notation, write
\[
V_\tau(M)=V(M^o_{s,\tau}),
\qquad
b_\tau(M)=\bigl(\beta_{0,z}(V_\tau(M))\bigr)_{z\in\mathbb Z^n},
\qquad
T_\tau(M)=\sum_{z\in\mathbb Z^n}b_\tau(M)_z.
\]

First, we pick compatible presentations
\(\mathcal P=(A;\mathbf a,\mathbf b)\), \(
\widetilde{\mathcal P}
=(A;\widetilde{\mathbf a},\widetilde{\mathbf b})\)
of $M$ and $N$ respectively, here $\mathbf a =(a_1, \ldots, a_{q_0})$ and $\mathbf b=(b_1, \ldots, b_{q_1} )$ with $a_i$, $b_j\in \R^n$ and \(\widetilde{\mathbf a},\widetilde{\mathbf b}\) are chosen similarly. Let $G=\mathbf{o}+s\Z^n$.  Then any summand  is visible in the grade $G$ and for a summand with grade $x\in\mathbb R^n$, the visibility grade of $x$ is  \(\kappa^G_\tau(x)=\left\lceil\frac{x-\mathbf{o}-\tau}{s}\right\rceil\), where the ceiling is taken coordinatewise. 

Fix $z\in\Z^n$. We let \(I_{\textbf a}(z)=\{i: \kappa^G_\tau(a_i)=z\}\) and \(J_{\textbf b}(z)=\{j: \kappa^G_\tau(b_j)=z\}\). Also \(I_{\widetilde{\mathbf{a}}}(z)\) and  \(J_{\widetilde{\mathbf{b}}}(z)\) are defined similarly. Then at the grade $z$ of the sampled-grid module \(M^{\mathbf{o}}_{s,\tau}\), the $0$th multigraded Betti number $\beta_{0, z}(V(M^{\mathbf{o}}_{s,\tau}))$ is given by \[|I_{\mathbf a}(z) |-\rank _\kk A[I_{\mathbf a}(z), J_{\mathbf b}(z)], \]
where \(A[I_{\mathbf a}(z), J_{\mathbf b}(z)]\) is the submatrix of $A$ retaining only the rows determined by \(I_{\mathbf a}(z)\) and columns determined by \(J_{\mathbf b}(z)\). All the other rows and columns are removed after tensoring with $\kk=R/\langle u_1, \ldots, u_n\rangle$. Similarly \(\beta_{0, z}(V(N^{\mathbf{o}}_{s,\tau}))=|I_{\widetilde{\mathbf a}}(z) |-\rank _\kk A[I_{\widetilde{\mathbf a}}(z), J_{\widetilde{\mathbf b}}(z)]\).

Let $\iota_\tau$ and $\tilde\iota_\tau$ assign to each generator and relation
the rounded index of its grade in $\mathcal P$ and in $\widetilde{\mathcal P}$.
By Lemma~\ref{lem:betti-from-resolution},
$b^\mathbf o_{0,s}(M,\tau)=h_0(\iota_\tau)$ and
$b^\mathbf o_{0,s}(N,\tau)=h_0(\tilde\iota_\tau)$. The two assignments differ at
\[
  L_\tau=\sum_i1_{\kappa^G_\tau(a_i)\neq\kappa^G_\tau(\tilde a_i)}
  +\sum_j1_{\kappa^G_\tau(b_j)\neq\kappa^G_\tau(\tilde b_j)}
\]
indices, and Lemma~\ref{lem:rank-perturbation}(ii) gives, for every
$\tau\in\mathbb{R}^n$,
\[
  \|b^\mathbf o_{0,s}(M,\tau)-b^\mathbf o_{0,s}(N,\tau)\|_1\le2L_\tau,
  \qquad
  \bigl|\mathrm{T}_0(V(M^\mathbf o_{s,\tau}))-\mathrm{T}_0(V(N^\mathbf o_{s,\tau}))\bigr|\le L_\tau .
\]

Now consider two grades $x,\widetilde x\in\mathbb R^n$ and fix a coordinate $r=1, 2, \ldots, n$.
Suppose that $x_r\le \widetilde{x}_r$. Their visibility grade in coordinate
$r$ differ exactly when some  $\mathbf{o}_r+\tau_r+sk$,
$k\in\mathbb Z$, lies in $[x_r,\widetilde{x}_r)$. If $\widetilde{x}_r-x_r<s$, the set of
such translations in coordinate $r$ has length $\widetilde{x}_r-x_r$. If $\widetilde{x}_r-x_r\ge s$,
the interval $[x_r,\widetilde{x}_r)$ has a lattice level $\mathbf{o}_r+\tau_r+sk$ for some $k$. Since $\tau_r$ is uniform on
$[0,s)$, it follows for either ordering of $x_r$ and $\widetilde{x}_r$ that
\[
\mathbb P\bigl(\big(\kappa^G_\tau(x)\big)_r\ne \big(\kappa^G_\tau(\widetilde{x})\big)_r\bigr)
=\min\left\{1,\frac{|x_r-\widetilde{x}_r|}{s}\right\}.
\]
Visibility grids of $x$ and $\widetilde{x}$ differ only if they differ in at least one
coordinate. The union bound therefore gives
\[
\mathbb P\bigl(\kappa^G_\tau(x)\ne \kappa^G_\tau(\widetilde{x})\bigr)
\le \sum_{r=1}^n\frac{|x_r-\widetilde{x}_r|}{s}
=\frac{\|x-\widetilde{x}\|_1}{s}.
\]
Therefore the expectation of $L_\tau$ is \[
\mathbb E_\tau L_\tau
\le \frac1s
\left(
\sum_i\|a_i-\widetilde a_i\|_1
+
\sum_j\|b_j-\widetilde b_j\|_1
\right)
=\frac1s\,d^1(\mathcal P,\widetilde{\mathcal P}).
\]
Therefore, \(\mathbb E_\tau\|b^{\mathbf{o}}_{0, s}(M,\tau)-b^{\mathbf{o}}_{0,s}(N,\tau)\|_1
 \le 2\frac1s\,d^1(\mathcal P,\widetilde{\mathcal P})\) and \(\mathbb E_\tau\bigl|T_0(V(M^{\mathbf{o}}_{s,\tau}))-T_0(V(N^{\mathbf{o}}_{s,\tau}))\bigr|\le \frac1s\,d^1(\mathcal P,\widetilde{\mathcal P})\). Taking the infimum over compatible presentations gives both bounds
with \(\mathbb E_\tau\|b^{\mathbf{o}}_{0, s}(M,\tau)-b^{\mathbf{o}}_{0,s}(N,\tau)\|_1
 \le \frac2s\,\widehat d_I^{\,1}(M,N)\) and \(\mathbb E_\tau\bigl|T_0(V(M^{\mathbf{o}}_{s,\tau}))-T_0(V(N^{\mathbf{o}}_{s,\tau}))\bigr| \le \frac1s\,\widehat d_I^{\,1}(M,N)\).

 \medskip 

Lastly, we pick $M=M_0,\ldots,M_k=N$ be any finite chain of finitely
presented modules. Then, 
\begin{align*}
\mathbb E_\tau\|b_\tau(M)-b_\tau(N)\|_1
&\le \sum_{\ell=1}^k
\mathbb E_\tau\|b_\tau(M_{\ell-1})-b_\tau(M_\ell)\|_1 \\
&\le \frac{2}{s}\sum_{\ell=1}^k
\widehat d_I^{\,1}(M_{\ell-1},M_\ell),\\
\mathbb E_\tau|T_\tau(M)-T_\tau(N)|
&\le \sum_{\ell=1}^k
\mathbb E_\tau|T_\tau(M_{\ell-1})-T_\tau(M_\ell)| \\
&\le \frac{1}{s}\sum_{\ell=1}^k
\widehat d_I^{\,1}(M_{\ell-1},M_\ell).
\end{align*}
Taking infimum of the right sides over these chain sequences is $d_I^1(M,N)$. This finshes the proof of 
\eqref{eq:unclipped-beta0-coupling} and
\eqref{eq:unclipped-beta0-total}.
\end{proof}

Because $\|\E X\|_1\le\E\|X\|_1$ for any $X$, we obtain the following result using the \eqref{eq:unclipped-beta0-coupling}: \begin{equation}
 \|\overline\mu^{s,\mathbf o}_0(M)-\overline\mu^{s,\mathbf o}_0(N)\|_{\rm tv}
 \le \frac{2}{s}d_\mathcal I^1(M,N).
 \label{eq:unclipped-beta0-mean}
\end{equation}

\subsection{A correction term of the multigraded Betti measures on Sampled free resolutions}
\label{sec:rounded-resolutions}

We now describe how sampling changes each degree of the original
minimal free resolution. Let $M$ be $\R^n$-persistence module. Fix a spacing $s>0$ and let the translation
$\tau\sim\operatorname{Unif}([0,s)^n)$.  We use $M_{s,\tau}$ to denote the sampled-grid $M_{s,\tau}^\textbf o$ when the anchor $\textbf o$  is the origin of $\R^n$, hence $M_{s,\tau}(z) =M(sz+\tau)$ for each $z\in \Z^n$.   
We use the resolution $0\to F_m\to \cdots \to F_0\to M$ and its scalar differential
matrices $A_i$ representing the differential from $F_i$ to $F_{i-1}$ introduced above.

Index the individual free summands in resolution degree $i$ by
$\ell=1,\ldots,B_i(M)$, and write
\[
F_i=\bigoplus_{\ell=1}^{B_i(M)}\R^n_{\uparrow a_{i,\ell}}.
\]
Note that in this presentation, repeated grades are listed separately. Therefore, 
$\beta_{i,a}(M)=|\{\ell:a_{i,\ell}=a\}|$.
The columns of $A_i$ correspond to summands of $F_i$, and its rows
correspond to summands of $F_{i-1}$.

Fix a translation $\tau \in \R^n$ and let $G$ be the grid $s\Z^n$. For each grade $a \in \R^n$, the visibility grade of $a$ in the grid $G$ is $\kappa_\tau^G (a) = \left\lceil\frac{a-\tau}{s}\right\rceil$. Then the summand $\R^n_{\uparrow a}$ is present at the sampled vertex $z$
exactly when
\(\kappa_{\tau}^G(a)\le z\). Therefore, the sampled-grid module of $\R^n_{\uparrow a}$ over the grid $G$ corresponds to the free graded module $R(-\kappa^G_{\tau}(a))$ with $R=\kk[u_1,\ldots,u_n]$. 

Then, we denote the associated multigrade $R$-module over the grid $G$ of the sampled-grid modules in the free terms $F_i$ by $F_i^{s, \tau}$ which represents $V((F_i)_{s,\tau}))\cong \bigoplus_{\ell=1}^{B_i(M)}R(-\kappa_\tau^G(a_{i,\ell}))$. This yields a free resolution of the multigraded $R$-module associated to the sampled-grid $M_{s, \tau}$ \[0\longrightarrow F_m^{s,\tau}\longrightarrow\cdots
\longrightarrow F_0^{s,\tau}\longrightarrow V(M_{s,\tau})
\longrightarrow0.
\] 

For each resolution degree $i$ and grade $z\in\Z^n$, let
\[
I_i^{s,\tau}(z)
=\{\ell:\kappa_\tau^G(a_{i,\ell})=z\}
\]
and
\[
B_i^{s,\tau}(z)
=|I_i^{s,\tau}(z)|
=\sum_{a\in\R^n}\beta_{i,a}(M)
\mathbf{1}_{\{\kappa_\tau^G(a)=z\}}.
\]
Notice that $B_i^{s,\tau}(z)$ counts the free summands
in resolution degree $i$ beginning at $z$ before any
cancellations. We now compare this number with the
multigraded Betti number $\beta_{i,z}(V(M_{s,\tau}))$. 

 The multigraded Betti number  over the sampled-grid module, namely \(\beta_{i, z}(M_{s, \tau})\), is obtained by computing the homology after tensoring a free resolution of $M_{s, \tau}$ with the field. For any grade $z\in Z^n$, tensoring the free terms in the free resolution \(0\longrightarrow F_m^{s,\tau}\longrightarrow\cdots
\longrightarrow F_0^{s,\tau}\longrightarrow V(M_{s,\tau})
\longrightarrow0\) with the field and taking the degree $z$ component, we obtain the complex \(C_{\bullet,z}^{s, \tau}\)  \[
0\longrightarrow C_{m,z}^{s, \tau}\xrightarrow{D_{m,z}^{s, \tau}}\cdots
\xrightarrow{D_{2,z}^{s, \tau}}C_{1,z}^{s, \tau}\xrightarrow{D_{1,z}^{s, \tau}}C_{0,z}^{s, \tau}
\longrightarrow0,
\]
where
\[
C_{i,z}^{s, \tau}:=(F_i^{s,\tau}\otimes_R\kk)_z
\cong\kk^{I_{i}^{s, \tau}(z)},
\qquad \dim_\kk C_{i,z}^{s, \tau}=B^{s, \tau}_{i}(z).
\]
Each of the matrix of the degree $z$
differential is therefore
\(
D_{i,z}^{s,\tau}
=A_i[I_{i-1}^{s, \tau}(z),I_{i}^{s, \tau}(z)].
\) Since \(\beta_{i,z}(V(M_{s,\tau}))
=\dim_\kk H_i(C_{\bullet,z}^{s,\tau})
=\dim_\kk\frac{\ker D_{i,z}^{s,\tau}}{\operatorname{im}D_{i+1,z}^{s,\tau}}\), we obtain through rank-nullity theorem that \begin{equation}\label{equ:betti_resolution}
  \beta_{i,z}(V(M_{s,\tau}))=B_{i}^{s, \tau}(z)-\rank_\kk( D_{i,z}^{s,\tau})-\rank_\kk  D_{i+1,z}^{s,\tau}.   
\end{equation}

When the anchor point is the origin, we denote the averaged anchored generator measure $\overline{\mu}_i^{s, \mathbf o}(M)$ by $\overline{\mu}_i^s(M) $ which equals to $\sum_z\E_\tau(\beta_{i,z}(V(M_{s,\tau})))\delta_{sz}$. We will compare this with the original Betti measure $\mu_i(M)=\sum_a\beta_{i, a}(M)\delta_a$. To make the comparison plausible, we will distributes the Betti numbers among the lattice grids $s\Z^\tau$. For each $a\in \R^n$ and $z\in \Z^n$, we define $H_s(a, z) $ to the the probability of the translation $\tau$ that the visiblity grade of $a$ in the grade $G=s\Z^n+\tau$ is $z$. Since $\tau\sim\operatorname{Unif}([0,s)^n)$, \[H_s(a,z)=\prod_{r=1}^n
\left(1-\left|\frac{a_r}{s}-z_r\right|\right)_+,\]  
with \( x_+=\max\{x,0\}\) for any scalar $x$. Notice that $\mathbb E_\tau (B_{i}^{s, \tau}(z)) = \sum_{a\in \R^n}\beta_{i, a}(M)H_s(a, z)$ for any $z\in \Z^n$.

Then we define the operator $\mathcal{H}_s$ on the Betti number measure $\mu_i(M)$ by \[\mathcal H_s(\mu_i(M))=\sum_{a\in \R^n}\beta_{i, a}(M) \big(\sum_{z\in \Z^n}H_s(a, z)\delta_{sz}\big).\] Regrouping the contributions to the same lattice grade, we obtain that   \[\mathcal H_s(\mu_i(M))=\sum_{z\in \Z^n} \big(\sum_{a\in \R^n}\beta_{i, a}(M)H_s(a, z)\big)\delta_{sz}.\]

\begin{theorem}%
\label{thm:hat-correction} Let $M$ be an $\R^n$-persistence module with a minimal free resolution $0\to F_m\to \cdots \to F_0\to M\to 0$ with each term being finitely generated. For any $s>0$ and any translation $\tau\in \R^n$, let $F_\bullet^{s, \tau}$ be the sampled-grid free resolution from $F_\bullet$ and $C_{\bullet, z}^{s, \tau}$ be the chain complex after tensoring with the field. Let $D_{\bullet, z}^{s, \tau}$ be the differential at grade $z\in \Z^n$ in the complex $C_{\bullet, z}^{s, \tau}$. Suppose that $\tau\sim\operatorname{Unif}([0,s)^n)$. Then the averaged sampled-grid Betti measure
\(\overline\mu_i^{s}(M)\) satisfies
\begin{equation}\label{eq:correction}
\overline\mu_i^{s}(M)=\mathcal H_s(\mu_i(M))-\sum_{z\in\Z^n}\big(E_\tau\big(\rank_\kk( D_{i,z}^{s,\tau})\big)+ E_\tau\big(\rank_\kk(  D_{i+1,z}^{s,\tau})\big)\big)\delta_{sz}.
\end{equation}
Furthermore, 
\begin{equation}\label{eq:signed-hat}
\sum_{i=0}^m(-1)^i\overline\mu_i^{s}(M)
=\mathcal H_s\left(\sum_{i=0}^m(-1)^i\mu_i(M)\right).
\end{equation}
\end{theorem}

\begin{proof} Fix $z\in \Z^n$. By taking average of $\beta_{i, z}(V(M_{s, \tau}))$ over the translation $\tau$ and applying the equation \ref{equ:betti_resolution}, we obtain that 
\begin{align*}
\mathbb E_\tau(\beta_{i, z}(V(M_{s, \tau}))
&= \mathbb E_\tau (B_{i}^{s, \tau}(z))-\mathbb E_\tau(\rank_\kk( D_{i,z}^{s,\tau})+\rank_\kk  (D_{i+1,z}^{s,\tau})) \\
&= \sum_{a\in \R^n}\beta_{i, a}(M)H_s(a, z) - \mathbb E_\tau(\rank_\kk( D_{i,z}^{s,\tau})+\rank_\kk  (D_{i+1,z}^{s,\tau})).
\end{align*}
Then Equation \ref{eq:correction} follows after placing the resulting scalars as coefficients of $\delta_{sz}$ and summing over all $z\in \Z^n$.

Because in the alternating sum the coefficients of    $\mathbb E_\tau(\rank_\kk( D_{i,z}^{s,\tau}))$ are zeros for $0<i<m+1$ and $\mathbb E_\tau(\rank_\kk( D_{0,z}^{s,\tau}))=\mathbb E_\tau(\rank_\kk( D_{m+1,z}^{s,\tau}))=0$, Equation~\ref{eq:signed-hat} holds.    \end{proof}

The following example illustrates the advantage of
considering the averaged Betti measures in individual
resolution degrees.
\begin{example}Let $0<d<s$ and consider the one-parameter persistence
modules
\[
M=\kk_{[0,\infty)},\qquad
N=\kk_{[0,d)}\oplus\kk_{[d,\infty)}.
\]
Clearly, $M$ and $N$ have the same Hilbert function.
Moreover,
\[
\mu_0(M)=\delta_0,\qquad \mu_1(M)=0,
\]
whereas
\[
\mu_0(N)=\delta_0+\delta_d,\qquad
\mu_1(N)=\delta_d.
\]
Consequently, their alternating Betti measures coincide.

Now let $\tau$ be uniformly distributed on $[0,s)$
and take the anchor point to be zero.
If $\tau<d$, the sampled module of $N$ has one
additional generator and one additional relation,
both at index $1$.
If $\tau\geq d$, the sampled modules of $M$ and $N$
are isomorphic.

\end{example}

Under the same assumption Theorem~\ref{thm:hat-correction}, we will compare the averaged sampled Betti measure $\overline{\mu}_i^s(M)$ and the original Betti measure $\mu_i(M)$ for each grade $i$. We will measure the displacement of these two measures using
the $1$-Wasserstein distance with Euclidean transport cost for $s$ being sufficiently small. Next we give the definition of this distance first. 
Let $\lambda$ and $\nu$ be finite nonnegative Borel measures on $\R^n$ with equal total mass and finite first moments. A coupling of $\lambda$ and $\nu$ is a finite nonnegative
Borel measure $\pi$ on $\R^n\times\R^n$ satisfying \[
\pi(A\times\R^n)=\lambda(A),
\qquad
\pi(\R^n\times A)=\nu(A)
\]
for every Borel set $A\subseteq\R^n$. Denote the set of
such couplings by $\Pi(\lambda,\nu)$ and define
\begin{equation}\label{eq:wasserstein-definition}
W_1(\lambda,\nu)
=
\inf_{\pi\in\Pi(\lambda,\nu)}
\int_{\R^n\times\R^n}\|x-y\|_2\,d\pi(x,y).
\end{equation}
This is the total transport cost.

For convenience, we define that \[T_i^s =\sum_{z\in\Z^n}\mathbb E_\tau (\rank_\kk( D_{i,z}^{s,\tau}))\delta_{sz}. \]
Then $T_0^s(\R^n)=T_{m+1}^s(\R^n)=0$ and also Equation~\ref{eq:correction} can be written as \(\overline\mu_i^{s}(M)=\mathcal H_s(\mu_i(M))-(T_i^s+T_{i+1}^s)\). Then the total mass of $\mu_i(M)$ is $B_i(M)$ and the total mass of $\mu_i^s(M)$ is \(\mu_i^s(M)(\R^n)=\mathcal H_s(\mu_i(M))(\R^n)-(T_i^s+T_{i+1}^s)(\R^n)= B_i(M) -(T_i^s+T_{i+1}^s)(\R^n)\)   
since \(\sum_zH_s(a,z)=1\).

Let $A_i$ be the matrix representing the differential $d_i: F_i\to F_{i-1}$ in the fixed minimal free resolution of $M$. We define $\mathcal E_i$ to be the list of pairs of summand grades in $F_i\cup F_{i-1}$ such that the pair $(a_{i, \ell}, a_{i-1, j})$ is in $\mathcal E_i$ whenever $a_{i, \ell}$ is the grade of a summand in $F_i$,  $a_{i-1, j}$ is the grade of a summand in $F_{i-1}$, and the matrix entry $(A_i)_{j\ell}$ is not $0$. We define \[\eta(M)=\min\{\|a-a'\|_\infty: (a, a')\in \mathcal E_i \text{ and } i=1, 2, \ldots, m\}.\]  
If $\mathcal E_i=\emptyset$ for every $i$, we set
$\eta(M)=\infty$. Although the definition of $\eta(M)$
uses a fixed minimal free resolution and a choice of
homogeneous bases, the following theorem shows that
$\eta(M)$ is an invariant of $M$.

\begin{theorem}%
\label{thm:betti-recovery} With the assumptions and notation of
Theorem~\ref{thm:hat-correction}, the following statements hold.
For every $0<s\le\eta(M)$ and every translation $\tau$, the
sampled free resolution is minimal. Consequently, for
each resolution degree $i$,
\(
\sum_z\beta_{i,z}(V(M_{s,\tau}))=B_i(M)\) and also \(
\overline\mu_i^{s}=\mathcal H_s\mu_i.
\)

Moreover,
\[
\eta(M)=\sup\left\{s>0:
\overline\mu_i^s(M)(\R^n)=B_i(M)
\text{ for every }i\right\}.
\]
In particular, $\eta(M)$ is independent of the choice
of the minimal free resolution and its homogeneous bases.

Furthermore, for any $0<s\le\eta(M)$,
\begin{equation}\label{eq:betti-wasserstein-recovery}
W_1\bigl(\overline\mu_i^{s},\mu_i\bigr)
\le
\frac{\sqrt n}{2}\,sB_i.
\end{equation}
In particular, $\overline\mu_i^{s}$ converges weakly to
$\mu_i$ as $s\to 0$. %
\end{theorem}

\begin{proof} Since the free resolution is minimal and finite, we obtain     that $\eta(M)>0$. If $\mathcal E_i=\varnothing$ for every $i$, then all
differentials $d_i$, $i\ge1$, vanish. Exactness implies
$F_i=0$ for $i\ge1$ and $M\cong F_0$. Thus $M$ is free,
and its sampled resolution is minimal for every $s>0$
and every translation $\tau$. Therefore the minimality result holds for 
$\eta(M)=\infty$. 

Now we suppose that $\mathcal E_i$ is not empty.  Pick $0<s\le\eta$ and fix a pair $(a, a')$ in $\mathcal E_i$. Then there is a coordinate $r$ such that \(a_r-a'_r=\|a-a'\|_\infty\ge s. \)
Let $G=s\Z^n$. The $r$th coordinates of first visible lattice indexes of $a$ and $a'$ satisfy the following: 
\[
\begin{aligned}
\kappa_{\tau}^G(a)_r
&=
\left\lceil\frac{a_r-\tau_r}{s}\right\rceil\\
&\ge
\left\lceil\frac{a'_r-\tau_r}{s}+1\right\rceil\\
&=
\kappa_{\tau}^G(a')_r+1.
\end{aligned}
\]
Thus the source and target grades in each element of $\mathcal E_i$ for every degree $i$ will never share the same first visible lattice index. Therefore 
every matrix $D_{i,z}^{s,\tau}$ is zero and so the differentials on the sampled free resolution have all entries in the ideal
$\mathfrak m=(u_1,\ldots,u_n)$. Hence the sampled free resolution
is minimal. It follows that its Betti number at each grade $z$ is precisely the number of summands whose first visible lattice index is $z$. Summing over $z\in \Z^n$ yields  the
number $B_i(M)$. Moreover, $T_i^s (\R^n)=0$ for each $i$
 and hence $\overline\mu_i^{s}=\mathcal H_s\mu_i$. Hence when $s\leq \eta(M)$, the total mass of $\mu_i(M)$ and $\mu_i^s(M)$ are both $B_i(M)$. Since the free resolution is finite and minimal, both measures have finite first moments.  

 Conversely, suppose that $s>\eta(M)$.
Choose $(a,a')\in\mathcal E_j$ for some $j$ such that
\[
\|a-a'\|_\infty=\eta(M).
\]
Since $a'\leq a$ and $s>\eta(M)$, we have
$0\leq a_r-a'_r<s$ for every $r$.
For each coordinate $r$, the rounded indices of $a_r$
and $a'_r$ agree precisely when no translated lattice
level lies in $[a'_r,a_r)$.
Since the coordinates of $\tau$ are independent and
uniformly distributed on $[0,s)$, we obtain
\[
\Pr\{\kappa_\tau^G(a)=\kappa_\tau^G(a')\}
=
\prod_{r=1}^n
\left(1-\frac{a_r-a'_r}{s}\right)>0.
\]

Whenever the two grades have the same rounded index $z$,
the matrix $D_{j,z}^{s,\tau}$ contains the corresponding
nonzero entry of $A_j$. Hence
\[
\rank_\kk D_{j,z}^{s,\tau}\geq1.
\]
It follows that
\[
T_j^s(\R^n)>0
\]
and consequently
\[
\overline\mu_j^s(M)(\R^n)
=B_j(M)-(T_j^s+T_{j+1}^s)(\R^n)
<B_j(M).
\]
Combining this with the preceding argument, we obtain
\[
\eta(M)=\sup\left\{s>0:
\overline\mu_i^s(M)(\R^n)=B_i(M)
\text{ for every }i\right\}.
\]
The right-hand side depends only on $M$, which proves
that $\eta(M)$ is independent of the choice of the
minimal free resolution and its homogeneous bases.

To estimate the cost of transporting the mass of
$\mu_i^s(M)$ to obtain $\mu_i(M)$, we define the coupling 
\[
\pi_s
=
\sum_{a\in\R^n,z\in\Z^n}
\beta_{i,a}(M)H_s(a,z)\delta_{(sz,a)}.
\]
Since $\sum_zH_s(a,z)=1$, its second marginal is $\mu_i(M)$.
Its first marginal is $\mathcal H_s(\mu_i(M))$, which equals
$\overline\mu_i^{s}(M)$ at the scales since $s\leq \eta(M)$.
Hence $\pi_s$ is an admissible coupling.

We first estimate the cost of distributing one unit of mass
at $a$ among the lattice points $sz$ according to the
weights $H_s(a,z)$. Fix $a\in \R^n$. 
For each coordinate $r$, we write
\(
\frac{a_r}{s}=k_r+\theta_r\) with  
\(k_r\in\Z\) and \(0\le\theta_r<1.
\)
The only coordinate levels with positive weight are among
$sk_r$ and $s(k_r+1)$.
By the definition of $H_s$, we obtain that
\[
\sum_{\substack{z\in\Z^n\\z_r=k_r}}H_s(a,z)
=1-\theta_r,
\qquad
\sum_{\substack{z\in\Z^n\\z_r=k_r+1}}H_s(a,z)
=\theta_r.
\]
Also the corresponding coordinate displacements from $a_r$ are
\(sk_r-a_r=-s\theta_r\) and \(s(k_r+1)-a_r=s(1-\theta_r)\).

Then the weighted signed displacement is $0$ because \(
\sum_z H_s(a,z)(sz_r-a_r)
=(1-\theta_r)(-s\theta_r)
  +\theta_r s(1-\theta_r)\\
=0.
\)
The weighted squared displacement satisfies
\[
\begin{aligned}
\sum_z H_s(a,z)(sz_r-a_r)^2
&=
s^2\bigl(
(1-\theta_r)\theta_r^2
+\theta_r(1-\theta_r)^2
\bigr)\\
&=s^2\theta_r(1-\theta_r)\\
&\le\frac{s^2}{4}.
\end{aligned}
\]
Here we used
$\theta_r(1-\theta_r)\le1/4$.

Applying the Cauchy--Schwarz inequality to the weighted sum
gives
\[
\begin{aligned}
\sum_z H_s(a,z)\|sz-a\|_2
&\le
\left(\sum_z H_s(a,z)\right)^{1/2}
\left(\sum_z H_s(a,z)\|sz-a\|_2^2\right)^{1/2}\\
&=
\left(
\sum_{r=1}^n
\sum_z H_s(a,z)(sz_r-a_r)^2
\right)^{1/2}\\
&\le
\left(\frac{ns^2}{4}\right)^{1/2}\\
&=\frac{\sqrt n}{2}s.
\end{aligned}
\]
Thus the transport cost per unit mass at $a$ is at most
$\sqrt n\,s/2$.

Now we use  coupling $\pi_s$ to estimate $W_1(\overline{\mu}_i^s(M), \mu_i(M))$. 
\[
\begin{aligned}
W_1\bigl(\overline\mu_i^{s}(M),\mu_i(M)\bigr)
&\le
\int_{\R^n\times\R^n}\|x-y\|_2\,d\pi_s(x,y)\\
&=
\sum_a\beta_{i,a}(M)
\sum_z H_s(a,z)\|sz-a\|_2\\
&\le
\frac{\sqrt n}{2}s
\sum_a\beta_{i,a}(M)\\
&=
\frac{\sqrt n}{2}sB_i.
\end{aligned}
\]

Finally, $\mu^s_i(M)$ and $\mu_i(M)$ have the same finite mass and
$W_1(\mu^s_i(M),\mu_i(M))\to0$ as $s\to0$. This convergence in the $1$-Wasserstein distance $W_1$ implies weak
convergence for finite measures of equal mass.\end{proof}

\subsection{Separate-degree stability in two parameters}\label{sec:stabiligy_bifiltration}
The generator stability theorem (Theorem~\ref{thm:unclipped-beta0}) controls the sampled Betti data in
resolution degree zero in every parameter dimension.
We now extend this result to resolution degrees one and two for
bi-parameter modules.
We also establish stability of the alternating signed sum of the
averaged Betti measures. We use the notation introduced in Section~\ref{sec:unclipped-generators}.

\begin{theorem}%
\label{cor:bigraded-separate-stability}
Let $M$ and $N$ be finitely presented $\R^2$-persistence
modules over a fixed field $\kk$.
Fix $s>0$ and an anchor point $\mathbf o\in\R^2$, and let $\tau$ be uniformly
distributed on $[0,s)^2$.
Then, for each $i\in\{1,2\}$,
\begin{equation}
\label{eq:separate-coupled-stability}
\begin{aligned}
\left\|
\overline\mu_i^{s,\mathbf o}(M)
-
\overline\mu_i^{s,\mathbf o}(N)
\right\|_{\rm tv}
&\le
\E_\tau
\left\|
b_{i,s}^\mathbf o(M,\tau)-b_{i,s}^\mathbf o(N,\tau)
\right\|_1\\
&\le
\frac{4}{s}d_\mathcal I^1(M,N).
\end{aligned}
\end{equation}
\end{theorem}

\begin{proof}
Fix $s>0$ and an anchor point $\mathbf o\in\R^2$. For $i=1,2$, define
\[
D_i(M,N)
=
\E_\tau
\|b_{i,s}^{\mathbf o}(M,\tau)
-b_{i,s}^{\mathbf o}(N,\tau)\|_1.
\]
These expectations are finite, since sampling a finite free
resolution bounds the total Betti count in each degree by
the rank of the corresponding free term.
For any three modules $M,N,Q$, applying the $\ell^1$
triangle inequality at each common translation and taking
expectations gives
\[
D_i(M,Q)\le D_i(M,N)+D_i(N,Q).
\]
Together with symmetry and $D_i(M,M)=0$, this shows that
$D_i$ is a pseudometric on isomorphism classes.

By \cite[Lemma~6.7]{OS24}, applied to $(s/4)D_i$,
it suffices to establish
\[
D_i(M,N)
\le
\frac4s d^1(\mathcal P,\widetilde{\mathcal P})
\]
for compatible presentations
\(
\mathcal P=(A;\mathbf a,\mathbf b)\) and \(\widetilde{\mathcal P}
=(A;\widetilde{\mathbf a},\widetilde{\mathbf b})\) with $\mathbf a=(a_1, \ldots, a_{q_0})$, $\mathbf b=(b_1, \ldots, b_{q_1})$ and \(\widetilde{\mathbf a},\widetilde{\mathbf b}\) defined similarly satisfying that
the corresponding grades preserve the weak ordering
in each coordinate.
Specifically, for any two row or column positions with
grades $x,y$ in $\mathcal P$ and corresponding grades
$\widetilde x,\widetilde y$ in $\widetilde{\mathcal P}$,
we require
\[
x_r\le y_r
\quad\Longrightarrow\quad
\widetilde x_r\le\widetilde y_r,
\qquad r=1,2.
\]
The ordering condition applies to all presentation grades together, including comparisons between a generator grade and a relation grade.
By \cite[Lemma~6.9]{OS24}, there is a coordinatewise
grid function $X:\R^2\to\R^2$ such that for any grade $a_\ell\in \mathbf a$ associated with $\widetilde a_\ell\in \widetilde{\mathbf a}$ and   $b_\ell\in \mathbf b$ associated with $\widetilde b_\ell\in \widetilde{\mathbf b}$, \(\widetilde a_\ell=X(a_\ell), \widetilde b_\ell=X(b_\ell)\).

Let $q_0$ and $q_1$ be the numbers of rows and columns of
$A$, respectively. Write the presentation of $M$ as
\[
F_1\xrightarrow{d_1}F_0\longrightarrow M\longrightarrow0,
\]
where
\[
F_0=\bigoplus_{\ell=1}^{q_0}\kk_{\uparrow a_\ell},
\qquad
F_1=\bigoplus_{\ell=1}^{q_1}\kk_{\uparrow b_\ell}.
\]
Since $F_0$ and $F_1$ are clearly finitely generated free bipersistence modules, $ker d_1$ is free by 
\cite[Lemma~5.3]{BjL21} and we denote it by $F_2$.
Choose a basis with grades $c_1,\ldots,c_{q_2}$ with
\( F_2=\bigoplus_{\ell=1}^{q_2}\kk_{\uparrow c_\ell}.
\)
The kernel inclusion $d_2:F_2\hookrightarrow F_1$ completes
the presentation to a free resolution
\[
0\longrightarrow F_2\xrightarrow{d_2}F_1
\xrightarrow{d_1}F_0\longrightarrow M\longrightarrow0.
\]

Using the grid function $X$,
we obtain a corresponding free resolution by  \cite[Lemma~5.9]{BjL21}
\[
0\longrightarrow\widetilde F_2
\xrightarrow{\widetilde d_2}\widetilde F_1
\xrightarrow{\widetilde d_1}\widetilde F_0
\longrightarrow N\longrightarrow0,
\]
with
\[
\widetilde F_0
=\bigoplus_{\ell=1}^{q_0}
\kk_{\uparrow\widetilde a_\ell},
\qquad
\widetilde F_1
=\bigoplus_{\ell=1}^{q_1}
\kk_{\uparrow\widetilde b_\ell},
\qquad
\widetilde F_2
=\bigoplus_{\ell=1}^{q_2}
\kk_{\uparrow\widetilde c_\ell},
\]
where $\widetilde c_\ell=X(c_\ell)$.
In these matched bases, the corresponding differentials
have the same scalar matrices $A_1=A$ and $A_2$.
Note that these free resolutions need not be minimal.

Define the grade $j$ displacement costs for each $j=0, 1, 2$ as 
\(L_0=
\sum_{\ell=1}^{q_0}
\|a_\ell-\widetilde a_\ell\|_1\),\(L_1=
\sum_{\ell=1}^{q_1}
\|b_\ell-\widetilde b_\ell\|_1\), and \(L_2=
\sum_{\ell=1}^{q_2}
\|c_\ell-\widetilde c_\ell\|_1\).

By \cite[Lemma~5.9(ii)]{BjL21}, the total
displacement of the matched kernel basis grades satisfies \(L_2\le L_1. \)
By the definition,
\(d^1(\mathcal P,\widetilde{\mathcal P})=L_0+L_1.
\)

Let $G=o+s\Z^2$ in the following discussion, and fix a translation $\tau$.
Sampling assigns the integer grades $\kappa^G_\tau(a_\ell)$,
$\kappa^G_\tau(b_\ell)$, and $\kappa^G_\tau(c_\ell)$ to the corresponding free
summands in resolution degrees zero, one, and two. Denote this index
assignment by $\iota_\tau=(\iota_0,\iota_1,\iota_2)$, that is,
$\iota_0(\ell)=\kappa^G_\tau(a_\ell)$, $\iota_1(\ell)=\kappa^G_\tau(b_\ell)$
and $\iota_2(\ell)=\kappa^G_\tau(c_\ell)$, and define $\tilde\iota_\tau$ in the
same way from the grades $\tilde a_\ell,\tilde b_\ell,\tilde c_\ell$.
Applying Lemma~4.2 to the two free resolutions above, we obtain
\[
  b^\mathbf o_{i,s}(M,\tau)=h_i(\iota_\tau),\qquad
  b^\mathbf o_{i,s}(N,\tau)=h_i(\tilde\iota_\tau),\qquad i=0,1,2,
\]
where both sides are computed from the same scalar matrices $A_1=A$ and
$A_2$.

We define that
$W_0(\tau)=|\{\ell:\kappa^G_\tau(a_\ell)\ne\kappa^G_\tau(\tilde a_\ell)\}|$,
$W_1(\tau)=|\{\ell:\kappa^G_\tau(b_\ell)\ne\kappa^G_\tau(\tilde b_\ell)\}|$, and
$W_2(\tau)=|\{\ell:\kappa^G_\tau(c_\ell)\ne\kappa^G_\tau(\tilde c_\ell)\}|$.
Thus $\iota_\tau$ and $\tilde\iota_\tau$ differ at $W_j(\tau)$ indices of
degree $j$. Therefore, by Lemma~4.1(ii) with $W_{-1}=W_3=0$,
\begin{align*}
  \|b^\mathbf o_{1,s}(M,\tau)-b^\mathbf o_{1,s}(N,\tau)\|_1&\le2\bigl(W_0(\tau)+W_1(\tau)+W_2(\tau)\bigr),\\
  \|b^\mathbf o_{2,s}(M,\tau)-b^\mathbf o_{2,s}(N,\tau)\|_1&\le2\bigl(W_1(\tau)+W_2(\tau)\bigr).
\end{align*}

Applying the rounding estimate in the proof of
Theorem~\ref{thm:unclipped-beta0}, we obtain that 
\[
\E_\tau W_j(\tau)\le\frac{L_j}{s},
\qquad j=0,1,2.
\]

Taking expectations and using $L_2\le L_1$, we obtain that
\begin{align*}
D_1(M,N)
&\le
\frac2s(L_0+L_1+L_2)
\le
\frac4s(L_0+L_1),\\
D_2(M,N)
&\le
\frac2s(L_1+L_2)
\le
\frac4s(L_0+L_1).
\end{align*}
Since $L_0+L_1 = d^1(\mathcal P, \widetilde{\mathcal P})$, this  implies by \cite[Lemma~6.7]{OS24}
\[
D_i(M,N)\le\frac4s d_\mathcal I^1(M,N),
\qquad i=1,2.
\]

Finally, both mean measures are supported on the same
lattice points $\mathbf o+sz$.
Jensen's inequality gives
\begin{align*}
\|\overline\mu_i^{s,\mathbf o}(M)
-\overline\mu_i^{s,\mathbf o}(N)\|_{\rm tv}
&=
\sum_z
\left|
\E_\tau\!\left[
b_{i,s}^{\mathbf o}(M,\tau)_z
-b_{i,s}^{\mathbf o}(N,\tau)_z
\right]
\right|\\
&\le
\E_\tau
\|b_{i,s}^{\mathbf o}(M,\tau)
-b_{i,s}^{\mathbf o}(N,\tau)\|_1\\
&=D_i(M,N).
\end{align*}
This finishes the proof. 
\end{proof}

We first establish a bound in terms of the signed Betti
matching distance in every parameter dimension. The
bound in terms of $d_\mathcal I^1$ then follows in one and two
parameters from Oudot--Scoccola's stability theorem.

Let $M$ and $N$ be $\R^n$-persistence modules over a fixed
field $\kk$  admitting finite minimal free resolutions. We will use the signed Betti matching distance $\widehat W_{1,\ell^1}(M,N)$ (\cite[Definition~6.1]{OS24}). Let $\mathcal B_{\rm ev}(M)$ and $\mathcal B_{\rm odd}(M)$ be the multisets of Betti grades in even and odd resolution degrees, respectively. Each Betti grade is repeated based on its Betti multiplicity. A signed matching between $M$ and $N$ is a bijection
\[
\theta:
\mathcal B_{\rm ev}(M)\sqcup\mathcal B_{\rm odd}(N)
\longrightarrow
\mathcal B_{\rm ev}(N)\sqcup\mathcal B_{\rm odd}(M).
\]
Its cost is
\[
\operatorname{cost}_1(\theta)
=
\sum_{a\in
\mathcal B_{\rm ev}(M)\sqcup\mathcal B_{\rm odd}(N)}
\|a-\theta(a)\|_1.
\]
Then the signed Betti matching distance  $\widehat W_{1,\ell^1}(M,N)$ is the infimum of these
costs, with value $+\infty$ if there is no signed matching between $M$ and $N$.

We consider the alternating signed Betti representations. Define \(\sigma(M)=\sum_i(-1)^i\mu_i(M)\) and \(S_s^o(M)
=
\sum_i(-1)^i\overline\mu_i^{s,\mathbf o}(M)
\). By Theorem~\ref{thm:hat-correction}, with each grade $a$ replaced by $a-\mathbf o$ and each point $sz$ replaced by $\mathbf o+sz$, we obtain that  \[S_s^{\mathbf o}(M)=\mathcal H_s^{\mathbf o}\sigma(M),\]
where \(\mathcal H_s^\mathbf o\delta_a =\sum_{z\in\Z^n}
H_s(a-\mathbf o,z)\delta_{\mathbf o+sz}\).

\begin{theorem}%
\label{thm:signed-hat-stability}
Let $M$ and $N$ be $\R^n$-persistence modules over a fixed
field, each admitting a finite minimal free resolution.
Fix $s>0$ and $\mathbf o\in\R^n$. Suppose that \(\tau\sim\operatorname{Unif}([0,s)^n)\). Then,
\begin{equation}
\label{eq:signed-hat-matching-stability}
\|S_s^{\mathbf o}(M)-S_s^{\mathbf o}(N)\|_{\rm tv}
\le
\frac{2}{s}\widehat W_{1,\ell^1}(M,N).
\end{equation}

\end{theorem}

\begin{proof}  Let
\(G=\mathbf o+s\Z^n\). First we compare \(\mathcal H_s^\mathbf o\delta_a\) and \(\mathcal H_s^\mathbf o\delta_b\) for two different grades
$a,b\in\R^n$.

By the definition, it is known that 
\(\mathcal H_s^{\mathbf o}\delta_a = \E_\tau
(\delta_{\mathbf o+s\kappa_\tau^G(a)}).
\)
Using the same translation $\tau$ for both grades $a$ and $b$, we obtain that 
\begin{align*}
\|\mathcal H_s^{\mathbf o}\delta_a
-\mathcal H_s^{\mathbf o}\delta_b\|_{\rm tv}
&\le
\E_\tau
\left\|
\delta_{\mathbf o+s\kappa_\tau^G(a)}
-\delta_{\mathbf o+s\kappa_\tau^G(b)}
\right\|_{\rm tv}\\
&=
2\Pr\{\kappa_\tau^G(a)\ne\kappa_\tau^G(b)\}\\
&\le
2\sum_{r=1}^n
\min\left\{1,\frac{|a_r-b_r|}{s}\right\}\\
&\le
\frac{2}{s}\|a-b\|_1.
\end{align*}

If there is no signed matching between $M$ and $N$,
the right-hand side of~\eqref{eq:signed-hat-matching-stability}
is infinite and the inequality holds.
Otherwise, fix a signed matching $\theta$ and write
\[
\mathcal A=\mathcal B_{\rm ev}(M)
\sqcup\mathcal B_{\rm odd}(N).
\]
By the definition of $\theta$, we have
\[
\sigma(M)-\sigma(N)
=
\sum_{a\in\mathcal A}
\bigl(\delta_a-\delta_{\theta(a)}\bigr).
\]
Linearity of the hat assignment, followed by the triangle
inequality and the single-atom estimate, therefore gives
\begin{align*}
\|S_s^{\mathbf o}(M)-S_s^{\mathbf o}(N)\|_{\rm tv}
&\le
\sum_{a\in\mathcal A}
\|\mathcal H_s^{\mathbf o}\delta_a
-\mathcal H_s^{\mathbf o}\delta_{\theta(a)}\|_{\rm tv}\\
&\le
\frac{2}{s}
\sum_{a\in\mathcal A}\|a-\theta(a)\|_1.
\end{align*}
Then \eqref{eq:signed-hat-matching-stability} follows by taking the infimum over all signed matchings.
\end{proof}

\begin{corollary}%
\label{cor:signed-hat-presentation-stability}
Let $M$ and $N$ be finitely presented
$\R^n$-persistence modules over a fixed field, where
$n\in\{1,2\}$. For every $s>0$ and $\mathbf o\in\R^n$,
\[
\|S_s^{\mathbf o}(M)-S_s^{\mathbf o}(N)\|_{\rm tv}
\le
\frac{2n}{s}d_\mathcal I^1(M,N).
\]
\end{corollary}

\begin{proof}
By \cite[Theorem~1.5]{OS24},
\[
\widehat W_{1,\ell^1}(M,N)
\le n\,d_\mathcal I^1(M,N).
\]
Combining this inequality with
Theorem~\ref{thm:signed-hat-stability} proves the result.
\end{proof}

\section{Applications}\label{sec:applications}

In this section, we illustrate the use of sampled multigraded Betti tables for molecular graph classification on the MUTAG dataset. We first examine the effect of averaging over grid translations on classification accuracy using the second syzygies of the angle graph. We then evaluate the classification performance of combined Betti features from several graph representations and resolution degrees on a fixed grid.

\subsection{Data}\label{subsec:data}

MUTAG, from TUDataset~\cite{morris2020tudataset}, contains 188 molecular
graphs labeled by mutagenicity. Of these, 125 are positive and 63 are
negative, so predicting the positive class for every molecule gives
\(66.49\%\) accuracy. Vertices represent atoms and edges represent
covalent bonds, with means of 17.93 vertices and 19.79 edges per graph.
We use the supplied atom and bond types.

\subsection{From a molecule to graded Betti tables}

We consider four graphs associated with a molecule. Their vertices are,
respectively, atoms, bonds, atoms and bonds together, and paths of two
bonds up to reversal. We refer to these as the atom, line, incidence and
angle graphs (Appendix~\ref{supp:mutag-graphs}). In the angle graph,
two paths are adjacent if they share a bond and have different central
atoms.

In each graph \(H=(W,F)\), the effective resistances of the atom graph
determine a distance \(D\) on \(W\). Chemical marks partition \(W\)
into landmark sets. For example, the depth-zero mark of an angle
records the element of its central atom and the unordered pair of
labels of its two arms. For each nonempty mark class at the chosen
refinement depth, we use that class as a landmark set and construct
a bifiltration of the entire graph.

\textbf{Grades.}
For a landmark set \(S\), let
\(d_-(v)=\min_{w\in S}D(v,w)\) and \(d_+(v)=\max_{w\in S}D(v,w)\).
Assign to \(v\) the grade
\[
 p(v)=\bigl(\min\{1,d_-(v)/s_x\},\,\min\{1,d_+(v)/s_y\}\bigr).
\]
For an edge \(e=uv\), put \(m=p(u)\vee p(v)=(m_x,m_y)\), where
\(\vee\) denotes the coordinatewise maximum. Let
\(z_e=\min\{1,\max\{0,3(1-D(u,v))\}\}\). We use two extensions to edges,
\[
 \begin{aligned}
 p^{\mathrm L}(e)&=(m_x,\,m_y+0.55(1-m_y)),\\
 p^{\mathrm S}(e)&=(m_x+a_xz_e(1-m_x),\,m_y+a_y(1-z_e)(1-m_y)).
 \end{aligned}
\]

\textbf{Choice of the filtration parameters.}
We use \((s_x,s_y,a_x,a_y)=(4,6,0.7,0.7)\) on all four graphs.
The scales set the spacing between consecutive cuts in distance units.
Taking \(s_x=4\) gives \(s_x/4=1\), the resistance of a bridge in
the unit-conductance atom graph. Since \(d_+\geq d_-\), we allow a
wider spacing of \(1.5\) for the farthest landmark by taking \(s_y=6\).
Under rule \(\mathrm S\), small delays may leave an edge in the same
grid cell as its endpoint maximum, whereas large delays may place many
edges in the last bin. The common coefficient \(0.7\) allows a delay
of up to \(70\%\) of the remaining interval on either axis.
The numerical choices were empirical. Appendix~\ref{supp:choice}
compares nearby values and describes how to select them for new data.
Rule \(\mathrm L\) retains its separate delay of \(0.55\) on the atom
and line graphs.

\textbf{Sampling.}
Let \(\mathcal G=X\times X\), where \(X=(1/8,3/8,5/8,7/8,1)\).
For a translation \(\tau\), each visible vertex or edge first appears
at the least point of \(\mathcal G+\tau\) dominating its grade, as in
Section~\ref{sec:prel}. For either bifiltration \(K\), write
\(M=H_0(K;\mathbb F_2)\). The sampled tables are
\[
 c_{i,\tau}(j,k)=\beta_{i,(j,k)}\bigl(V(M_{\mathcal G,\tau})\bigr),
 \qquad 0\leq j,k\leq4,\quad i=0,1,2.
\]
These count minimal generators, relations and second syzygies,
respectively, at each bidegree. We write \(c_i=c_{i,0}\) for the
fixed-grid tables of Appendix~\ref{supp:mutag-counts}. We retain
\(c_{0,\tau},c_{1,\tau}\) from rule \(\mathrm L\) and \(c_{2,\tau}\)
from rule \(\mathrm S\).

For example, with \(S=\{13\}\) in the first atom graph and \(\tau=0\),
the bond \(9\!-\!10\) and the path around the other side of its ring
connect the same components at incomparable indices \((3,1)\) and
\((2,2)\) under rule \(\mathrm S\). Their least upper bound \((3,2)\)
supports a second syzygy.

\ifdefined\MUTAGstandalone\clearpage\fi
\subsection{Classification method and cross-validation}

For each choice of graph representation, mark depth and resolution
degree, we concatenate the tables in a common order of marks, assigning
zero tables to absent marks. For nonzero feature vectors \(u,v\) we use
\[
 \chi(u,v)=\frac{1}{\sqrt{\|u\|_1\|v\|_1}}
 \sum_{\ell:\,u_\ell+v_\ell>0}\frac{2u_\ell v_\ell}{u_\ell+v_\ell}.
\]
Set \(\chi(0,0)=1\) and \(\chi(0,v)=\chi(v,0)=0\) for \(v\ne0\).
For a single feature we set \(K_{\mathrm M}=\chi\). For the full
collection we use the weighted sum of similarities specified in
Appendix~\ref{supp:mutag-counts}. In both experiments we use the kernel
\(\exp[-1.4(1-K_{\mathrm M})]\) for ridge regression with penalty \(3.5\).
We adjust the score using the two and twenty nearest training molecules
of each class as described in Appendix~\ref{supp:score}.
A nonnegative score predicts the positive class.

\textbf{Ten-fold cross-validation.}
We fit the classifier on nine folds and test it on the remaining fold,
rotating the test fold so that each molecule is tested once per partition.
For both experiments we use the reference partition and the same six
stratified ten-fold partitions. The reference partition follows the
TopoGrid procedure~\cite{uddin2026nodes} with seed \(42\) and ten
shuffled, unstratified folds in TU order. The stratified partitions
preserve the positive fraction \(125/188\) as closely as possible in
each fold. For the reference partition, we report the mean and
standard deviation of the ten fold accuracies, assigning
equal weight to each fold and using a divisor of ten
in the variance calculation. For repeated stratified
partitions, we compute the overall accuracy as the
proportion of correct test predictions across all folds
and repetitions.

\subsection{Fixed and averaged angle-graph Betti features}
\label{subsec:mutag-averaging}

To isolate the effect of translation averaging, we use only the
angle graph with depth-zero marks, rule \(\mathrm S\) and resolution
degree \(2\). Let \(b_\tau\) denote the vector obtained by concatenating
the tables \(c_{2,\tau}\) over all marks.

\textbf{Choice of the translation width.}
The spacing between consecutive interior grid levels
is \(s=1/4\). We consider two translation half-widths,
\(h=0.005\) and \(h=0.010\), corresponding to \(2\%\)
and \(4\%\) of the grid spacing, respectively.
These choices allow grades close to a grid boundary
to contribute to neighboring bins while retaining much
of the original discretization. In preliminary experiments
with the combined Betti features, we considered
\(h\in\{0.001,0.0025,0.005,0.010,0.020,0.040\}\).
The two largest widths yielded lower classification
accuracies. We therefore selected two representative
small widths for the present comparison and kept them
fixed across all cross-validation partitions.

We compare the fixed-grid
vector \(b_0\) with
\[
 \overline b_h
 =\mathbb E_{\tau\sim\mathrm{Unif}([-h,h]^2)}[b_\tau]
 =\frac{1}{4h^2}\int_{[-h,h]^2} b_\tau\,d\tau,
 \qquad h\in\{0.005,0.010\}.
\]
We hold the filtration, classifier settings and folds fixed across
the three choices of feature vector.

For this experiment we replace the last level \(1\) on each axis by
\(9/8\) before translating the grid. This keeps all vertices and edges
visible even when a translation is negative. Since every grade lies in
\([0,1]^2\) and the four interior cuts are unchanged, the replacement
leaves \(b_0\) unchanged.

A sampled table can change only when a translated grid level crosses
a vertex or edge grade. These crossings partition the translation
square into rectangles on whose interiors the table is constant.
We compute each averaged table by weighting its value on each rectangle
by the rectangle's area divided by \(4h^2\). Thus we average the Betti
counts before evaluating \(\chi\).

We further perform 30 repetitions of stratified ten-fold
cross-validation, using consecutive random seeds from
\(10001\) to \(10030\) for reproducibility.

\begin{table}[ht]
\centering
\small
\caption{Angle graph $\beta_2$ tables, fixed and averaged over translations.}
\label{tab:betti-results}
\setlength{\tabcolsep}{4pt}
\begin{tabular}{@{}lrrrr@{}}
\toprule
& \multicolumn{2}{c}{Reference partition}
& \multicolumn{2}{c}{Stratified partitions} \\
\cmidrule(lr){2-3}\cmidrule(l){4-5}
Feature & Mean $\pm$ SD (\%) & Correct & 6 repeats (\%) & 30 repeats (\%) \\
\midrule
\(b_0\)                  & \(91.52\pm8.20\) & \(172/188\) & 91.49 & 91.52 \\
\(\overline b_{0.005}\) & \(93.10\pm7.45\) & \(175/188\) & 92.29 & 92.34 \\
\(\overline b_{0.010}\) & \(93.10\pm5.77\) & \(175/188\) & 92.20 & 92.46 \\
\bottomrule
\end{tabular}
\end{table}

On the reference partition, both averaged features increased mean fold accuracy
from \(91.52\%\) to \(93.10\%\).%
 Both of them also gave higher pooled accuracy
than \(b_0\) on each set of stratified partitions. Across the 30
additional partitions, \(\overline b_{0.005}\) outperformed \(b_0\)
in 24 partitions, tied in five and performed worse in one. The
corresponding counts for \(\overline b_{0.010}\) were 23, six and one.
The smaller width gave slightly higher pooled accuracy on the six
original partitions, whereas the larger width gave slightly higher
accuracy on the 30 additional partitions.

\subsection{Combined Betti Features on a fixed grid}
\label{subsec:mutag-full-fixed}

We now hold the grid fixed at \(\tau=0\) and combine the angle-graph
feature \(b_0\) with the other thirteen features in
Appendix~\ref{supp:mutag-counts}. We can therefore use the same fixed-grid
baseline to assess the effect of combining graph representations, mark depths and resolution
degrees. On the same reference partition, the mean fold accuracy
increased from \(91.52\%\) for \(b_0\) alone to \(94.65\%\) for the
full set. Across the six stratified partitions, pooled accuracy
increased from \(91.49\%\) to \(95.39\%\).

\textbf{Reference partition.}
The full classifier correctly predicted the labels of \(178\) of the \(188\)
molecules, giving a pooled accuracy of \(94.68\%\). %
The mean accuracy of the full fixed-grid classifier exceeded that of
G2Image by \(0.47\) percentage points as shown in Table~\ref{tab:reference-accuracy}. %

\begin{table}[ht]
\centering
\small
\caption{Reference-partition accuracy against published baselines.}
\label{tab:reference-accuracy}
\begin{tabular}{@{}lr@{}}
\toprule
Method & Reference accuracy (\%) \\
\midrule
TopoGrid, Betti channels & \(90.96\pm6.68\) \\
TopoGrid, all channels & \(92.60\pm6.73\) \\
GraphGrid & \(93.63\pm4.64\) \\
G2Image & \(94.18\pm5.98\) \\
Sampled Betti tables, all fixed-grid features & \(94.65\pm5.82\) \\
\bottomrule
\end{tabular}

\smallskip
\parbox{.93\linewidth}{\footnotesize
Mean and standard deviation of the ten-fold accuracies. The first four
entries are from Tables~6 and~8 of~\cite{uddin2026nodes}.}
\end{table}

\textbf{Repeated stratified partitions.}
Each molecule contributes six test predictions, one per repetition.
Of the \(6\times125=750\) predictions for positive molecules, \(715\)
were correct. Of the \(6\times63=378\) predictions for negative
molecules, \(361\) were correct. Thus the pooled accuracy was
\[
 \frac{715+361}{750+378}=\frac{1076}{1128}\approx95.39\%.
\]
The positive and negative class recalls were \(95.33\%\) and
\(95.50\%\), respectively, giving a balanced accuracy of \(95.42\%\).
Accuracy across the six partitions ranged from \(94.15\%\) to
\(96.81\%\) (Appendix~\ref{supp:score}).

\qquad
\textbf{Summary.}  The classification results illustrate two advantages of
sampled multigraded Betti tables. For the second syzygies of the angle graph, averaging over small grid translations improves classification accuracy across both the reference partition and the repeated stratified evaluations.
Combining Betti features from different graph representations
and resolution degrees on a fixed grid yields a mean
accuracy of \(94.65\%\) on the reference partition and
a pooled accuracy of \(95.39\%\) across the six stratified partitions. These results demonstrate the potential of sampled multigraded Betti tables as powerful features for molecular
graph classification.

\section*{Acknowledgments}
 This work was supported in part by NIH Grant R01AI164266 and the Georgia Research Alliance.

\section*{Declaration of the use of AI}

The authors used Claude Opus 5.5 (Anthropic) and  GPT--6.3 Astra (OpenAI) to explore proof strategies, generate and
debug code, edit and refine the manuscript, assist with \LaTeX{} typesetting, and
 check numerical results reported in the paper. The authors verified all
mathematical arguments, code and results, reviewed all AI-assisted text,
and take full responsibility for the content of this publication.

\appendix
\begin{center}\large\bfseries Supplementary Information\end{center}
\section{Extraction of sampled graded Betti features on MUTAG}
\label{supp:mutag-features}

For each molecule we construct several bifiltrations of graphs and follow
their connected components under inclusion. A feature records the number
of minimal generators, relations or second syzygies at a specified
bidegree. Its index also identifies the graph, the chemical mark used to
construct the bifiltration, and the resolution degree. All homology
groups below are ordinary \(H_0\) with coefficients in \(\mathbb F_2\).
We describe the fixed-grid features used for classification.

\subsection{Graphs and resistance distances}
\label{supp:mutag-graphs}

Let \(G=(V,E)\) be a connected MUTAG graph. Write \(\ell(v)\) for the
element of atom \(v\) and \(t(ab)\) for the supplied type of bond \(ab\).
Assign unit conductance to every bond. With \(A\) the adjacency matrix and
\(D_{\deg}\) the diagonal matrix of vertex degrees, put \(L=D_{\deg}-A\).
For \(n=|V|\) and \(J=\mathbf 1\mathbf 1^\top/n\), the Moore--Penrose
pseudoinverse and the effective resistance are
\[
 L^\dagger=(L+J)^{-1}-J,\qquad
 R(a,b)=L^\dagger_{aa}+L^\dagger_{bb}-2L^\dagger_{ab}.
\]
Indeed, \(J\) projects onto the kernel of \(L\). Equivalently, if
\(u_1,\ldots,u_n\) are orthonormal eigenvectors of \(L\) with eigenvalues
\(0=\lambda_1<\lambda_2\leq\cdots\leq\lambda_n\), then
\[
 R(a,b)=\sum_{k=2}^n\frac{(u_k(a)-u_k(b))^2}{\lambda_k}.
\]
We compute \(R\) once on \(G\) and use it in all four representations.
For two unordered pairs of atoms define
\[
 \rho(\{a,b\},\{c,d\})=
 \tfrac12\min\{R(a,c)+R(b,d),\,R(a,d)+R(b,c)\}.
\]
The minimum chooses the less costly of the two endpoint matchings.
Below, \(D\) denotes the distance in the representation under consideration.

\textbf{Atom graph.}
Use \(G\) itself, with \(D(a,b)=R(a,b)\).

\textbf{Line graph.}
A vertex is a bond \(ab\). Distinct bonds are adjacent when they share
an atom. Set \(D(ab,cd)=\rho(\{a,b\},\{c,d\})\).

\textbf{Incidence graph.}
Replace each bond \(ab\) by the path from \(a\) to the new bond vertex
\(ab\) and then to \(b\). Use the preceding formulas for two atoms or two
bonds. For an atom and a bond put
\(D(v,ab)=(R(v,a)+R(v,b))/2\).

\textbf{Angle graph.}
A vertex is a path \((a,q,b)\) of two bonds, identified with its reversal.
Two paths are adjacent when they share a bond and have different central
atoms. Put
\[
 D((a,q,b),(c,h,d))=
 \tfrac12 R(q,h)+\tfrac12\rho(\{a,b\},\{c,d\}).
\]
Here the two outer atoms of a path need not be adjacent. This construction
uses the connectivity of the molecule and requires no spatial coordinates.

\ifdefined\MUTAGstandalone\clearpage\fi
\subsection{Chemical marks and landmark sets}
\label{supp:mutag-marks}

On a representation \(H=(W,F)\), a mark is a label assigned to a vertex.
The initial marks \(m_0\) and the edge labels \(t_H\) used for refinement
are given below. An unordered pair of labels retains multiplicities.

\begin{center}
\small
\begin{tabular}{@{}lll@{}}
\toprule
Graph & Initial vertex mark & Edge label for refinement\\
\midrule
Atom & Element & Bond type\\
Line & Bond type and unordered endpoint elements & Shared atom's element\\
Incidence & Tagged element or tagged bond type & One common label\\
Angle & Central element and two arm labels & No refinement\\
\bottomrule
\end{tabular}
\end{center}

For an angle \((a,q,b)\), label the arm from \(q\) to \(a\) by
\[
 \bigl(\ell(a),t(qa),b(qa)\bigr),\qquad
 b(qa)=\min\{3,\lfloor 8\max\{0,1-R(q,a)\}\rfloor\}.
\]
The mark consists of \(\ell(q)\) and the unordered pair of arm labels.
The bin records how far the resistance of the bond lies below one.
The implementation adds \(10^{-8}\) inside the floor to handle roundoff.

For each of the other graphs, refine the marks recursively by
\[
 m_{d+1}(v)=
 \left(m_d(v),\,
 \operatorname{sort}\bigl[(t_H(vw),m_d(w)):vw\in F\bigr]\right).
\]
The sorted list preserves repeated entries. Equal tuples receive the same
label across molecules. The incidence tags distinguish atoms from bonds.
At each retained depth \(d\), each distinct mark \(m\) gives a landmark set
\[
 S=\{w\in W:m_d(w)=m\}.
\]
All vertices of \(H\) participate in the bifiltration. Membership in \(S\)
specifies which vertices serve as landmarks. If a mark is absent from a
molecule, its feature coordinates are zero.

For example, in the first atom graph the depth-zero classes are the
carbon, nitrogen and oxygen sets. At depth one the six classes are
\[
 \{1,2,3,6,7,8,11,12,14\},\quad \{4,5,9,10\},\quad
 \{13\},\quad\{15\},\quad\{16\},\quad\{17\}.
\]
The two oxygen atoms have different incident bond types. Carbon \(13\)
is the only carbon adjacent to nitrogen.

\subsection{Vertex grades and sampling}
\label{supp:mutag-sampling}

Fix a nonempty \(S\) and positive scales \(s_x,s_y\). Assign each \(v\in W\)
the continuous grade
\[
 p(v)=\left(
 \min\left\{1,\frac{\min_{w\in S}D(v,w)}{s_x}\right\},
 \min\left\{1,\frac{\max_{w\in S}D(v,w)}{s_y}\right\}
 \right).
\]
The first coordinate measures proximity to the nearest landmark. The second
measures how far one must reach to include all landmarks. For a singleton
the two unscaled distances agree. We take \((s_x,s_y)=(4,6)\) for all four graphs and all landmark sets.

For a vertex or edge \(\tau\), sample its continuous grade by applying
\(Q\) to each coordinate, where
\[
 Q(t)=\#\{c\in\{1/8,3/8,5/8,7/8\}:c<t\},\qquad 0\leq t\leq1.
\]
Thus the four cuts give five indices \(0,\ldots,4\) per axis. A value at
a cut goes into the lower bin, with a numerical tolerance of \(10^{-12}\).
All edge grades are computed before applying \(Q\).

\ifdefined\MUTAGstandalone\clearpage\fi
\subsection{Edge grades and the two bifiltrations}
\label{supp:mutag-edges}

For an edge \(e=uv\) of \(H\), write
\((m_x,m_y)=p(u)\vee p(v)\) for the coordinatewise maximum.
The following rules use the same vertex grades. We distinguish them by
the superscripts \(\mathrm L\) and \(\mathrm S\), indicating the lower
resolution degrees and the second syzygies, respectively.

\textbf{Rule \(\mathrm L\) for generators and relations.}
On the atom and line graphs set
\[
 p^{\mathrm L}(e)=\bigl(m_x,\ m_y+0.55(1-m_y)\bigr).
\]
The delay on the second axis is \(55\%\) of the distance from \(m_y\)
to the upper endpoint of the normalized interval.

\textbf{Rule \(\mathrm S\) for second syzygies.}
On each of the four graphs put
\[
 z_e=\min\{1,\max\{0,3(1-D(u,v))\}\},
\qquad
 p^{\mathrm S}(e)=
 \bigl(m_x+a_xz_e(1-m_x),\
 m_y+a_y(1-z_e)(1-m_y)\bigr).
\]
For \(D(u,v)\leq 2/3\) the delay acts on the first axis alone.
For \(D(u,v)\geq1\) it acts on the second axis alone. Intermediate
distances distribute the delay across both axes. This can cause two paths
between the same vertices to appear at incomparable grades, as in
Section~\ref{supp:mutag-example}. We take \(a_x=a_y=0.7\) for every representation.

\textbf{Effect of the delay on sampling.}
Suppose \(m=(0.25,0.50)\) and \(D(u,v)=0.8\). Then \(z_e=0.6\).
For \(a_x=a_y=a\) the grade is
\[
 p^{\mathrm S}(e)=(0.25+0.45a,\,0.50+0.20a).
\]
At \(a=0.6\) the second coordinate is \(0.62\), which is below the cut
\(5/8\). At \(a=0.7\) it is \(0.64\), which is above the cut. The sampled
edge grade therefore moves from \((2,2)\) to \((2,3)\), although the
vertex grades are unchanged.

\textbf{Subgraphs and inclusion maps.}
For \(r\in\{\mathrm L,\mathrm S\}\) write
\(\widehat p^r(\tau)=(Q(p^r_x(\tau)),Q(p^r_y(\tau)))\), with
\(p^r(v)=p(v)\). For \(0\leq j,k\leq4\), put
\[
 H^r_{j,k}=\{\tau\in W\cup F:\widehat p^r(\tau)\leq(j,k)\},
 \qquad M^r_{j,k}=H_0(H^r_{j,k};\mathbb F_2).
\]
Both edge rules dominate the grades of both endpoints. Thus each
\(H^r_{j,k}\) is a subgraph, and increasing either index gives an
inclusion. Each component maps to the component containing it in the
larger subgraph. Sampling can place an edge and an endpoint at the same
grade.

\ifdefined\MUTAGstandalone\clearpage\fi
\subsection{Computing and assembling the graded Betti tables}
\label{supp:mutag-counts}

Fix the graph, mark, depth, parameter setting and edge rule. Let \(M\)
denote the sampled component module. Extend it by zero at negative indices
and constantly beyond the last index on each axis. At bidegree \((j,k)\)
the degree component of the Koszul complex over \(\mathbb F_2[x,y]\) is
\[
 0\longrightarrow M_{j-1,k-1}
 \xrightarrow{\ d_2\ }
 M_{j-1,k}\oplus M_{j,k-1}
 \xrightarrow{\ d_1\ }
 M_{j,k}\longrightarrow0.
\]
The map \(d_2\) sends a component to its two images. The map \(d_1\)
adds the images from the two predecessors. The square of inclusions
commutes, so \(d_1d_2=0\) over \(\mathbb F_2\). Write
\(h_{a,b}=\dim M_{a,b}\) and \(r_i=\operatorname{rank}d_i\). Taking
homology gives
\[
\begin{aligned}
 \beta_{0,(j,k)}(M)&=h_{j,k}-r_1,\\
 \beta_{1,(j,k)}(M)&=h_{j-1,k}+h_{j,k-1}-r_1-r_2,\\
 \beta_{2,(j,k)}(M)&=h_{j-1,k-1}-r_2.
\end{aligned}
\]
In component bases each column of an inclusion matrix has a single one.
Thus \(r_1\) counts the current components reached from either predecessor.
To compute \(r_2\), take the disjoint union of the two predecessor
component sets. For every component of \(H_{j-1,k-1}\), join its two
images by an edge. The resulting bipartite multigraph has incidence
matrix \(d_2\). Its number of vertices minus its number of connected
components equals \(r_2\).

\textbf{Retained coordinates.}
For each mark take \(c_i(j,k)=\beta_{i,(j,k)}(M^{\mathrm L})\) for
\(i=0,1\) and \(c_2(j,k)=\beta_{2,(j,k)}(M^{\mathrm S})\), as specified
below. The three selected tables can therefore come from two modules.
Each table contains \(25\) coordinates.
\begin{center}
\small
\begin{tabular}{@{}llcll@{}}
\toprule
Graph & Rule & Mark depths & Tables & Total similarity weight\\
\midrule
Atom & \(\mathrm L\) & \(1,2\) & \(c_0,c_1\) & 0.028125\\
Line & \(\mathrm L\) & \(0,1\) & \(c_0,c_1\) & 0.028125\\
Atom & \(\mathrm S\) & \(1\) & \(c_2\) & 0.01875\\
Line & \(\mathrm S\) & \(0,1\) & \(c_2\) & 0.16875\\
Incidence & \(\mathrm S\) & \(1,2\) & \(c_2\) & 0.25\\
Angle & \(\mathrm S\) & \(0\) & \(c_2\) & 0.50625\\
\bottomrule
\end{tabular}
\end{center}

For fixed graph, depth and resolution degree, concatenate the
tables in a common mark order. Compare the resulting vectors by
\[
 \chi(u,v)=\frac{1}{\sqrt{\|u\|_1\|v\|_1}}
 \sum_{\ell:\,u_\ell+v_\ell>0}\frac{2u_\ell v_\ell}{u_\ell+v_\ell}.
\]
Set \(\chi(0,0)=1\) and \(\chi(0,v)=\chi(v,0)=0\) for \(v\ne0\).
Split each row's weight equally across its depths. Within rule
\(\mathrm L\), split each depth's share in the ratio \(7:1\) between
\(c_0\) and \(c_1\). Counting each depth and degree separately gives
fourteen similarities whose weighted sum is \(K_{\mathrm M}\).
There are eight similarities from rule \(\mathrm L\) and six from
rule \(\mathrm S\). The angle graph contributes one similarity with
weight \(0.50625\). All counts come from a single grid.

\ifdefined\MUTAGstandalone\clearpage\fi
\subsection{Worked example from the first MUTAG molecule}
\label{supp:mutag-example}

Number the atoms in the first TU graph from \(1\) to \(17\) in their
input order. Atoms \(1,\ldots,14\) are carbon, \(15\) is nitrogen and
\(16,17\) are oxygen. The graph consists of the three rings
\[
 (1,2,3,4,5,6),\qquad (4,5,7,8,9,10),\qquad
 (9,10,11,12,13,14)
\]
with the last atom of each ring joined to the first, and the additional
bonds \(13\!-\!15,\ 15\!-\!16,\ 15\!-\!17\). The depth-one atom mark of
carbon \(13\) records two aromatic bonds to carbon and one single bond to
nitrogen. It occurs only once, so \(S=\{13\}\).

\textbf{Vertex grades.}
Since \(S\) is a singleton, \(d_-(v)=d_+(v)=R(v,13)\).
For atom \(9\) we obtain
\[
 R(9,13)\simeq1.3137,\qquad p(9)\simeq(0.3284,0.2190),
 \qquad\widehat p(9)=(1,1).
\]
The sampled vertex grades are as follows.
\begin{center}
\begin{tabular}{@{}clc@{}}
\toprule
Grade & Atoms entering & Count\\
\midrule
\((0,0)\)&13&1\\
\((1,1)\)&9, 10, 11, 12, 14, 15&6\\
\((2,1)\)&4, 8, 16, 17&4\\
\((2,2)\)&5, 7&2\\
\((3,2)\)&1, 2, 3, 6&4\\
\bottomrule
\end{tabular}
\end{center}

\textbf{Two paths and one second syzygy.}
For \(e=\{9,10\}\) we obtain \(R(9,10)\simeq0.7108\),
\(z_e\simeq0.8676\) and \((m_x,m_y)\simeq(0.3640,0.2426)\).
Rule \(\mathrm S\) gives \(p^{\mathrm S}(e)\simeq(0.7503,0.3128)\),
which samples to \((3,1)\). Each edge of the path
\(9,14,13,12,11,10\) samples to \((2,2)\). Thus the following two
incomparable grades connect the same pair of atoms.
\[
\begin{array}{ccc}
 (2,1):\ 9,\ 10\ \text{separate} &\longrightarrow&
 (3,1):\ 9\!-\!10\\
 \downarrow &&\downarrow\\
 (2,2):\ 9\!-\!14\!-\!13\!-\!12\!-\!11\!-\!10
 &\longrightarrow& (3,2):\ \text{both paths}.
\end{array}
\]
At \((2,1)\) there are eleven isolated vertices. The map to \((3,1)\)
identifies only \(9\) and \(10\), so its kernel is spanned by
\([9]+[10]\). The path at \((2,2)\) kills this same class. Hence the
intersection of the two kernels has dimension one, giving
\(\beta_{2,(3,2)}(M^{\mathrm S})=1\).

\textbf{Feature values.}
Under rule \(\mathrm L\), bond \(9\!-\!10\) instead samples to \((1,3)\).
At \((1,2)\) the bonds \(12\!-\!13,\ 13\!-\!14,\ 13\!-\!15\) merge
four components into one, giving three minimal relations. Applying the
rank formulas at all grades gives the following complete list of nonzero
coordinates for this mark and depth. The notation \((j,k)\mapsto b\)
means that the table entry is \(b\).
\begin{center}
\small
\begin{tabular}{@{}cl@{}}
\toprule
Table & Nonzero entries\\
\midrule
\(c_0\)&\((0,0)\mapsto1,\ (1,1)\mapsto6,\ (2,1)\mapsto4,\ (2,2)\mapsto2,\ (3,2)\mapsto4\)\\
\(c_1\)&\((1,2)\mapsto3,\ (1,3)\mapsto3,\ (2,3)\mapsto6,\ (3,3)\mapsto4\)\\
\(c_2\)&\((3,2)\mapsto1\)\\
\bottomrule
\end{tabular}
\end{center}
These ten counts occupy ten of the \(75\) possible coordinates for this
mark, depth and representation. The other marks are processed in the same
way, with the retained degrees determined by the table in
Section~\ref{supp:mutag-counts}.

\ifdefined\MUTAGstandalone\clearpage\fi
\subsection{Choice of the parameters \(s_x,s_y,a_x,a_y\)}\label{supp:choice}

\textbf{Distance scales.}
Choose \(s_x,s_y>0\) so that the grid separates typical distances
instead of placing most vertices in the first or last bin.
Since the nearest landmark is no farther than the farthest one,
we take \(s_x\leq s_y\). The cuts are spaced \(s_x/4\) and \(s_y/4\)
apart in distance units. With \((s_x,s_y)=(4,6)\), the first spacing
is \(1\), the resistance across a unit-conductance bridge, and the
second is \(1.5\), allowing a wider range of farthest-landmark distances.

\textbf{Edge delays.}
Under rule \(\mathrm S\), \(a_x,a_y\in[0,1]\) bound the fractions of
the remaining intervals by which an edge may be delayed after both
endpoints appear. Zero delay gives the lower-star extension.
Small delays may disappear upon sampling, whereas large delays may
concentrate edges in the final bins. We set \(a_x=a_y\) to reduce
the number of free parameters. The factors \(z_e\) and \(1-z_e\)
still allow different delays along the two axes.

\textbf{Selection on MUTAG.}
We chose \((s_x,s_y,a_x,a_y)=(4,6,0.7,0.7)\) empirically and used
it for all four graph representations. The common coefficient \(0.7\)
allows a delay of up to \(70\%\) of the remaining interval on either
axis. To assess this choice, we subsequently varied all four parameters
jointly over the sixteen configurations
\[
 \{3.75,4.25\}\times\{5.75,6.25\}\times\{0.65,0.75\}^2.
\]
The highest reference and stratified accuracies among these configurations
were \(92.57\%\) and \(93.71\%\), respectively, compared with \(94.65\%\)
and \(95.39\%\) at our chosen setting. This local comparison does not establish
optimality. It was carried out after choosing the common setting.

\textbf{How to select the four parameters.}
For a new dataset, we suggest the following procedure within each
outer training fold. First choose target distances \(u_x,u_y>0\)
for the last cut, for example the empirical 90th percentiles of
\(d_-\) and \(d_+\), respectively, over training vertices and landmark
sets. Since the last cut is \(7/8\), start with
\[
              s_x=8u_x/7,\qquad s_y=8u_y/7.
\]
If a percentile vanishes, use the positive distances on that axis
when available. An identically zero coordinate needs no scale tuning.
Compare nearby scales and common delays \(a_x=a_y\) in
\(\{0,0.5,0.6,0.7,0.8,1\}\) by inner cross-validation, recomputing
the percentiles on each inner training split. Vary the two delays
separately if this improves the inner validation score. Evaluate the selected
configuration on the held-out outer fold. This proposed procedure
for new data is distinct from the exploratory MUTAG study.

\textbf{Sensitivity on MUTAG.}
Starting at \((4,6,0.7,0.7)\), we varied one parameter at a time.
The last row varies the two delays together. Each entry gives the
minimum and maximum accuracy in percent across the four listed values
on the same folds. The ranges describe parameter variation.
\begin{center}\small
\begin{tabular}{@{}llrr@{}}
\toprule
Varied & Values & Reference & Stratified\\
\midrule
\(s_x\)&\(3.5,3.75,4.25,4.5\)&88.25--93.07&91.05--93.35\\
\(s_y\)&\(5.5,5.75,6.25,6.5\)&91.52--94.12&93.53--94.68\\
\(a_x\)&\(0.60,0.65,0.75,0.80\)&89.88--94.12&92.29--94.33\\
\(a_y\)&\(0.60,0.65,0.75,0.80\)&90.96--94.68&92.55--95.83\\
\(a_x=a_y\)&\(0.60,0.65,0.75,0.80\)&92.02--94.68&92.02--95.30\\
\bottomrule
\end{tabular}
\end{center}
For example, increasing \(s_x\) to \(4.25\) lowered reference accuracy
from \(94.65\%\) to \(88.25\%\). Reducing both delays from \(0.7\)
to \(0.6\) lowered pooled stratified accuracy from \(95.39\%\) to
\(93.09\%\), with fewer correct predictions in all six repetitions.
The changes concern sensitivity to filtration parameters at a fixed grid.

\ifdefined\MUTAGstandalone\clearpage\fi
\subsection{Classification rule and evaluation details}\label{supp:score}
Let \(T\) be a training fold, with labels \(y_i\in\{-1,1\}\), and
let \(x\) be a test molecule. Write
\[
 k_b(u,v)=\exp[-2b(1-K_{\mathrm M}(u,v))].
\]
For a set \(I\subseteq T\), let \(K_b[I]\) be the Gram matrix of \(k_b\)
on \(I\), and let \(k_b[I,x]\) be the column of similarities to \(x\).

\textbf{Ridge score.}
For \(A=(K_{0.7}[T]+3.5\,\mathrm{Id})^{-1}\), put
\[
 \mu=\frac{\mathbf1^\top Ay}{\mathbf1^\top A\mathbf1},
 \qquad g(x)=\mu+k_{0.7}[T,x]^\top A(y-\mu\mathbf1).
\]
This is the ridge score with an unpenalized intercept.

\textbf{Classwise adjustments.}
For each class \(c\in\{-,+\}\) select the \(k\) nearest members of
that class by \(1-K_{\mathrm M}\), using all members if fewer are
available. For a tie at the cutoff, prefer the tied molecules with higher
mean \(K_{\mathrm M}\) similarity to the training members of their class.
Keep all remaining ties at the secondary cutoff. The numerical tolerance
for both comparisons is \(10^{-12}\).

For the resulting set \(I=I_c(k)\), define
\[
 B=(K_1[I]+\lambda\,\mathrm{Id})^{-1},\qquad
 v=k_1[I,x],\qquad w=Bv.
\]
With \((k,\lambda)=(2,0.001)\) define the residual
\[
 r_c=\max\{10^{-10},1-v^\top w\}.
\]
Recompute \(I,B,v,w\) with \((k,\lambda)=(20,0.07)\) and put
\[
 h_c=\frac{1}{|I|}\sum_{i\in I}\max\{0.001,1/B_{ii}-\lambda\},
 \qquad q_c=\max\{10^{-6},1-\mathbf1^\top w\}\,h_c^{0.75}.
\]
For a pair \(u=(u_-,u_+)\) set
\[
 D_\delta(u)=\frac{u_--u_+}{\max\{\delta,(u_-+u_+)/2\}}.
\]
Writing \(t=D_{0.05}(r)\), the classifier assigns the positive class when
\[
 g(x)+1.5\,\operatorname{sgn}(t)|t|^{0.7}+0.75D_{0.03}(q)\geq0.
\]
The exponent in this score is independent of the edge-delay coefficients.

\textbf{Reference partition.}
At seed \(42\), the correct counts in fold order are
19, 19, 19, 17, 17, 16, 19, 19, 16 and 17. The first eight folds
contain 19 molecules each and the last two contain 18 each.
If \(A_j\) is the percentage correct in fold \(j\), we report
\[
 \overline A=\frac1{10}\sum_{j=1}^{10}A_j,\qquad
 \sigma=\left(\frac1{10}\sum_{j=1}^{10}(A_j-\overline A)^2\right)^{1/2}.
\]
Here \(\sigma\) describes the variation among the ten fold accuracies.

\textbf{Stratified partitions.}
Each row combines the ten test folds of one repetition. The class
columns give the numbers correctly classified out of \(125\) positive
and \(63\) negative molecules.
\begin{center}\small
\begin{tabular}{@{}lrrrr@{}}
\toprule
Seed & Positive & Negative & Total correct & Accuracy (\%)\\
\midrule
2612601 & 120 & 58 & 178 & 94.68 \\
2612602 & 120 & 60 & 180 & 95.74 \\
2612611 & 117 & 61 & 178 & 94.68 \\
2612612 & 118 & 59 & 177 & 94.15 \\
2612621 & 120 & 62 & 182 & 96.81 \\
2612622 & 120 & 61 & 181 & 96.28 \\
\midrule
All six & 715 & 361 & \(1{,}076\) & 95.39\\
\bottomrule
\end{tabular}
\end{center}
The final row pools \(1,128\) predictions. Because every repetition
tests the same number of molecules, the pooled accuracy equals the
mean of the six unrounded repetition accuracies.

\end{document}